\documentclass[11pt,a4paper]{article}
\usepackage[margin=3cm,footskip=30pt]{geometry}
\usepackage[T1]{fontenc}
\usepackage{lmodern}
\usepackage{amsmath,amsthm,amssymb,mathtools}
\usepackage{microtype}
\usepackage{indentfirst,enumitem,needspace,etoolbox}
\usepackage{tikz}
\usepackage{hyperref}
\usepackage{bookmark}
\usepackage[all]{hypcap}
\hypersetup{
  colorlinks=true,linkcolor=blue,citecolor=red,urlcolor=blue,
  bookmarksnumbered=true
}

\makeatletter
\renewcommand{\section}{\@startsection{section}{1}{\z@}%
  {2.46ex plus .6ex minus .2ex}{1.2ex plus .2ex}%
  {\normalfont\large\bfseries\centering}}
\renewcommand{\subsection}{\@startsection{subsection}{2}{\z@}%
  {2ex plus .5ex minus .2ex}{.8ex plus .2ex}%
  {\normalfont\normalsize\bfseries}}
\makeatother
\renewenvironment{abstract}{%
  \vspace{-6pt}%
  \begin{center}\normalfont\bfseries\abstractname\vspace{-5pt}\end{center}%
  \begin{list}{}{%
    \setlength{\leftmargin}{36pt}\setlength{\rightmargin}{36pt}%
    \setlength{\listparindent}{1.5em}\setlength{\itemindent}{1.5em}%
    \setlength{\parsep}{0pt}\setlength{\topsep}{0pt}}%
  \item\relax\normalfont
}{\end{list}\vspace{3.2pt}}
\newcommand{\keywords}[1]{\par\smallskip\noindent\textbf{Keywords.} #1\par}
\newcommand{\msc}[1]{\par\noindent\textbf{Mathematics Subject Classification.} #1\par}

\theoremstyle{plain}
\newtheorem{theorem}{Theorem}[section]
\newtheorem{lemma}[theorem]{Lemma}
\newtheorem{proposition}[theorem]{Proposition}
\newtheorem{observation}[theorem]{Observation}
\newtheorem{corollary}[theorem]{Corollary}

\newtheorem{claim}[theorem]{Claim}
\theoremstyle{definition}

\theoremstyle{remark}

\newenvironment{theoremproof}[1]
  {\begin{proof}[\textbf{Proof of Theorem~\ref{#1}}]}{\end{proof}}

\setlist[enumerate,1]{wide=17pt,nosep,label=(\roman*),ref=\roman*,
  font=\normalfont,labelsep=.333em}
\newcommand{\partref}[1]{\textup{(\ref{#1})}}
\apptocmd{\thebibliography}{%
  \setlength{\itemsep}{1pt plus .5pt minus .7pt}%
  \setlength{\parsep}{0pt}\setlength{\parskip}{0pt}}{}{}

\newcommand{\C}{\mathcal C}
\newcommand{\M}{\mathcal M}
\newcommand{\B}{\mathcal B}
\newcommand{\A}{\mathcal A}
\newcommand{\ep}{\partial}
\newcommand{\casehead}[1]{\par\smallskip\noindent\textbf{#1.}\enspace}

\newcommand*{\papertitle}{Disjoint cycles in graphs with many vertices of large degree}
\hypersetup{pdftitle={\papertitle},pdfauthor={Yunshu Gao}}
\title{\papertitle}
\author{Yunshu Gao\thanks{School of Mathematics and Statistics, Ningxia University,
Yinchuan 750021, China. E-mail: \texttt{gysh2004@gmail.com}.}}
\date{}
\begin{document}
\maketitle

\begin{abstract}
Let $k\ge2$ be an integer. For a graph $G$, let $h_k(G)$ and $\ell_k(G)$
be the numbers of vertices of degree at least $2k$ and at most $2k-2$,
respectively. We prove that if $|G|\ge4k+1$ and
$h_k(G)-\ell_k(G)\ge2k$, then $G$ contains $k$ vertex-disjoint cycles.
This answers a question of Kierstead, Kostochka and McConvey~\cite{kkm17,kkm18}.
Both bounds are sharp.
\msc{05C38, 05C35, 05C70.}
\end{abstract}

\setlength{\abovedisplayskip}{6pt plus 2pt minus 2pt}
\setlength{\belowdisplayskip}{6pt plus 2pt minus 2pt}
\setlength{\belowdisplayshortskip}{4pt plus 2pt minus 1pt}
\setlength{\topsep}{6pt plus 2pt minus 2pt}
\setlength{\intextsep}{9pt plus 2pt minus 2pt}
\setlength{\textfloatsep}{11pt plus 2pt minus 2pt}

\section{Introduction}\label{sec:intro}

All graphs are finite and simple unless otherwise stated. Two subgraphs
are \emph{disjoint} if they have no common vertex. Write $n=|G|=|V(G)|$,
$e(G)=|E(G)|$ and let $c(G)$ denote the maximum number of disjoint cycles in $G$.
For an integer $k\ge1$, a vertex is \emph{high} if its degree is at least $2k$
and \emph{low} if its degree is at most $2k-2$. Let $h_k(G)$ and $\ell_k(G)$
count the high and low vertices, respectively.

Corr\'adi and Hajnal~\cite{ch} proved that $n\ge3k$ and $\delta(G)\ge2k$ imply
$c(G)\ge k$. For $k\ge3$, Dirac and Erd\H{o}s~\cite{de} obtained the same
conclusion from $h_k(G)-\ell_k(G)\ge k^2+2k-4$. Kierstead, Kostochka and
McConvey~\cite{kkm17} proved that $h_k(G)-\ell_k(G)\ge3k$ suffices for $k\ge2$.
They asked whether $2k$ suffices for $n\ge4k+1$ and proved that it does for
$n\ge19k$~\cite{kkm18}. Dirac and Erd\H{o}s~\cite{de} had settled the case $k=2$.
We answer the question affirmatively.
\begin{theorem}\label{thm:main}
Let $k\ge2$ be an integer and let $G$ be a graph on at least $4k+1$ vertices.
Suppose that $h_k(G)-\ell_k(G)\ge2k$. Then $G$ contains $k$ disjoint cycles.
\end{theorem}

Both bounds are best possible. For $n\ge4k+1$, $K_{2k-1,n-2k+1}$ has
$2k-1$ high vertices and no low vertices. Every cycle contains at least two
vertices of the smaller part, so $c(K_{2k-1,n-2k+1})<k$~\cite{kkm18}.
For the bound on $n$ we use the construction in~\cite{kkm17}. Delete all edges
spanned by a $k$-set $B$ in $K_{3k-1}$. Join a new vertex $x$ to every vertex
of $B$ and attach $k$ leaves to $x$. Of the $4k$ vertices, $3k$ are high and
$k$ are low. Any $k$ disjoint cycles would partition the $3k$ nonleaves
into triangles. This is impossible since $N_G(x)$ is independent.

For the rest of the paper let $k\ge2$ and write $z^+=\max\{z,0\}$.
\begin{corollary}\label{cor:order}
If $i\in\{0,\ldots,k\}$, $n\ge3k+i+1$ and
$h_k(G)-\ell_k(G)\ge3k-i$, then $G$ contains $k$ disjoint cycles.
\end{corollary}
\begin{proof}
Add $(4k+1-n)^+\le k-i$ isolated vertices to $G$. The resulting graph $H$
has order at least $4k+1$ and satisfies $h_k(H)-\ell_k(H)\ge3k-i-(k-i)=2k$.
Every cycle of $H$ lies in $G$, so Theorem~\ref{thm:main} gives $c(G)\ge k$.
\end{proof}

For $h_k(G)-\ell_k(G)\ge3k-i$, Kierstead, Kostochka and McConvey~\cite{kkm18}
proved that $n\ge16k+3i$ suffices. For $n\ge3k+1$, Corollary~\ref{cor:order}
with $i=0$ gives their bound of $3k$~\cite{kkm17} and hence the Corr\'adi--Hajnal theorem.
For $n=3k$, $h_k(G)-\ell_k(G)\ge3k$ means $\delta(G)\ge2k$, so
$\Delta(\overline G)\le k-1$. By the Hajnal--Szemer\'edi theorem~\cite{hsorig,hs},
$\overline G$ has an equitable $k$-colouring. Each colour class induces
a triangle in $G$. For $k\ge3$ the Dirac--Erd\H{o}s condition gives
$n\ge h_k(G)-\ell_k(G)\ge k^2+2k-4\ge3k+1$, so we can again take $i=0$.

Let $t_3$ be the maximum number of disjoint triangles in $G$. For $n\ge3k$,
Kierstead, Kostochka and McConvey~\cite{kkm17} proved that
$h_k(G)-\ell_k(G)\ge2k+t_3$ implies $c(G)\ge k$. For $n>3k$, Corollary~\ref{cor:order} with $i=\min\{k,n-3k-1\}$
gives the same conclusion if $h_k(G)-\ell_k(G)\ge3k-i=2k+(4k+1-n)^+$.
For $n=3k$ we have $t_3\le k<4k+1-n$. Thus for all $n\ge3k$ it suffices that
$h_k(G)-\ell_k(G)\ge2k+\min\{t_3,(4k+1-n)^+\}$.

\smallskip\noindent\emph{An equivalent form of Theorem~\ref{thm:main}.}
For $S\subseteq V(G)$ let $R=V(G)\setminus S$ and
$f_k(G,S)=|S|-|R|-\sum_{v\in S}(2k-d_G(v))^+$. The sum is the total degree deficit in $S$ relative to $2k$.
\begin{proposition}\label{prop:degree}
Let $k\ge2$ be an integer and let $S$ be a set of at least $3k+1$ vertices
of a graph $G$. If $f_k(G,S)\ge2k$, then $G$ contains $k$ disjoint cycles.
\end{proposition}

To deduce Theorem~\ref{thm:main} from Proposition~\ref{prop:degree}, take
$S=\{v\in V(G):d_G(v)\ge2k-1\}$. Then $|R|=\ell_k(G)$ and the sum
in $f_k(G,S)$ counts the $|S|-h_k(G)$ vertices of degree $2k-1$.
Thus $f_k(G,S)=h_k(G)-\ell_k(G)\ge2k$ and $2|S|\ge n+f_k(G,S)\ge6k+1$,
so $|S|\ge3k+1$. Conversely, under the hypotheses of Proposition~\ref{prop:degree},
attach $(2k-d_G(v))^+$ leaves to each $v\in S$ and add $f_k(G,S)-2k$ isolated
vertices. In the resulting graph $H$ every vertex of $S$ is high and
$|V(H)\setminus S|=|S|-2k$. Thus $|H|=2|S|-2k\ge4k+2$ and $h_k(H)-\ell_k(H)\ge2k$.
The $k$ disjoint cycles in $H$ given by Theorem~\ref{thm:main} lie in $G$.
\par We can choose $S$ from the degree sequence of $G$.
\begin{corollary}\label{cor:sequence}
Let $n\ge3k+1$ and let $d_1\ge\cdots\ge d_n$ be the degrees of $G$.
If $h_k(G)-\ell_k(G)\ge2k+\sum_{i=1}^{3k+1}(2k-2-d_i)^+$,
then $G$ contains $k$ disjoint cycles.
\end{corollary}
\begin{proof}
Write $V(G)=\{v_1,\ldots,v_n\}$ with $d_G(v_i)=d_i$. Initially let
$S=\{v_i:d_i\ge2k-1\}$, so $f_k(G,S)=h_k(G)-\ell_k(G)$. Add to $S$ each
low vertex $v_i$ with $i\le3k+1$. Each addition increases $|S|-|R|$ by two
and the sum in $f_k$ by $2k-d_i$. Now $|S|\ge3k+1$ and
$f_k(G,S)=h_k(G)-\ell_k(G)-\sum_{i=1}^{3k+1}(2k-2-d_i)^+\ge2k$.
Apply Proposition~\ref{prop:degree}.
\end{proof}

If $d_{3k+1}\ge2k-2$, the sum in Corollary~\ref{cor:sequence} vanishes.

\smallskip\noindent\emph{Avoiding prescribed vertices and edges.}
Deleting an edge of $G[R]$ preserves $f_k(G,S)$.
\begin{theorem}\label{thm:avoid}
Let $T\subseteq V(G)$, $H=G-T$ and $n'=|H|\ge3k+1$. Suppose that
$\delta(G)\ge2k+|T|$. Let $Z\subseteq V(H)$ have size $p\le n'-3k-1$.
For $D\subseteq E(H)$ let $d_D(v)$ count the edges of $D$ at $v$.
If $2p+\sum_{v\in V(H)\setminus Z}d_D(v)\le n'-2k$, then $c(H-D)\ge k$.
\end{theorem}
\begin{proof}
Let $S=V(H)\setminus Z$. For $v\in S$, $d_H(v)\ge d_G(v)-|T|\ge2k$,
so $(2k-d_{H-D}(v))^+\le d_D(v)$. Thus $|S|\ge3k+1$ and
$f_k(H-D,S)\ge n'-2p-\sum_{v\in S}d_D(v)\ge2k$. Apply Proposition~\ref{prop:degree}.
\end{proof}

The cycles avoid $T$ but may meet $Z$. Each edge of $D$ counts once per end outside $Z$.
\par\Needspace{5\baselineskip}\begin{corollary}\label{cor:delete}
Let $n\ge3k+1$, $\delta(G)\ge2k$ and $b=\lfloor(n-2k)/2\rfloor$.
\begin{enumerate}
\item\label{del:edges} Deleting at most $b$ edges of $G$ leaves $k$ disjoint cycles.
\item\label{del:mixed} For $Z\subseteq V(G)$ with $p=|Z|\le\min\{b,n-3k-1\}$,
deleting $E(G[Z])$ and at most $b-p$ other edges of $G$ leaves $k$ disjoint cycles.
\end{enumerate}
The bound $b$ in \partref{del:edges} is sharp for all $n,k$, and $b-p$ in \partref{del:mixed} is sharp for $p\ge2k$. If $n\ge6k-2$, $b$ is the largest $p\le n$
such that $c(G-E(G[Z]))\ge k$ for all such $G$ and all $p$-sets $Z\subseteq V(G)$.
\end{corollary}
\begin{proof}
Apply Theorem~\ref{thm:avoid} with $T=\varnothing$, $D$ the set of deleted edges
and $Z=\varnothing$ in \partref{del:edges}. In both parts
$|D\setminus E(G[Z])|\le b-p$, so $2p+\sum_{v\notin Z}d_D(v)\le2p+2(b-p)=2b\le n-2k$.

For sharpness we adapt the construction of Dirac and Erd\H{o}s~\cite{de}
described in~\cite{kkm17}. Write $n-2k=2b+\varepsilon$, $\varepsilon\in\{0,1\}$.
For $p=0$ or $2k\le p\le b+1$ take disjoint sets $X,Y,Z$ of sizes
$2k-1,2b+\varepsilon+1-p,p$, respectively. Let $X$ and $Z$ each induce a clique
and join every vertex of $X$ to every vertex of $Y$. Give each vertex of $Z$ exactly
one neighbour in $Y$ so that $\min\{p,|Y|\}$ vertices of $Y$ have a neighbour in $Z$.

On the $r=(2b+\varepsilon+1-2p)^+$ vertices of $Y$ with no neighbour in $Z$,
add a matching of size $\lfloor r/2\rfloor$. If $r$ is odd, join the remaining
vertex to another vertex of $Y$. This is possible since $|Y|\ge k+2$ for
$p=0$ and $|Y|\ge b\ge2k-1$ otherwise. Add no other edges.
Each vertex of $X$ has degree $2k-2+|Y|$ and each vertex of $Z$ has degree $p$.
Each vertex of $Y$ has $2k-1$ neighbours in $X$ and at least one in $Y\cup Z$.
Thus $\delta(G)\ge2k$.

Delete the edges of $G[Z]$ and the $\lceil r/2\rceil$ edges of $G[Y]$.
Now every vertex of $Z$ is a leaf and $Y$ is independent. Each cycle uses
at least two vertices of $X$, so $|X|=2k-1$ precludes $k$ disjoint cycles.
For $p=0$ or $2k\le p\le b$, $\lceil r/2\rceil=b-p+1$, proving sharpness. If $n\ge6k-2$,
then $b\le n-3k-1$ and $b+1\ge2k$. Thus \partref{del:mixed} applies with $p=b$.
For $p=b+1$ we have $r=0$, so $c(G-E(G[Z']))\le c(G-E(G[Z]))<k$
whenever $Z\subseteq Z'\subseteq V(G)$.
\end{proof}

\begin{corollary}\label{cor:odd}
Suppose that $n\ge3k+2$ is odd and $\delta(G)\ge2k$. If $D\subseteq E(G)$,
$|D|=(n-2k+1)/2$ and $c(G-D)<k$, then every vertex incident with an edge
of $D$ has degree $2k$ in $G$ and is incident with at most two edges of $D$.
\end{corollary}
\begin{proof}
By Proposition~\ref{prop:degree}, $f_k(G-D,V(G))\le2k-1$. Thus
$\sum_{v\in V(G)}(2k-d_{G-D}(v))^+\ge n-2k+1=2|D|=\sum_{v\in V(G)}d_D(v)$.
As $\delta(G)\ge2k$, each term on the left is at most $d_D(v)$. Hence
$f_k(G-D,V(G))=2k-1$ and $(2k-d_{G-D}(v))^+=d_D(v)$ for every $v$.
Thus $d_G(v)=2k$ if $d_D(v)>0$. If $d_D(v)\ge3$, then $S=V(G)\setminus\{v\}$
has size at least $3k+1$ and $f_k(G-D,S)=2k-3+d_D(v)\ge2k$, contrary to Proposition~\ref{prop:degree}.
\end{proof}

\smallskip\noindent\emph{Proof sketch of Theorem~\ref{thm:main}.}
Suppose that $(G,S)$ is a counterexample to Proposition~\ref{prop:degree}
with $|G|$ minimum and, subject to this, $e(G)$ minimum. Then $R$ is independent.
An \emph{$S$-path} is a path of positive length meeting $S$ precisely in its ends.
Attach $(2k-d_G(v))^+$ leaves to each $v\in S$. Lemma~\ref{lem:start} gives
a family $\C$ of $t$ disjoint cycles, each using at most three vertices of $S$,
and $2(k-t)$ disjoint $S$-paths outside $\C$. None uses a new leaf.

Write $V(\mathcal H)=\bigcup_{H\in\mathcal H}V(H)$ for a family $\mathcal H$ of subgraphs.
We now allow up to four vertices of $S$ on each cycle of $\C$, but still
require $2(k-t)$ disjoint $S$-paths in $F=G-V(\C)$. We maximize $t=|\C|$,
then minimize $|V(\C)|$ and finally maximize $|\M|+|V(\C)\cap R|$, where $\M$
is a maximum family of disjoint $S$-paths in $F$.

To add a cycle we must leave $2(r-1)$ disjoint $S$-paths, where $r=k-t$.
For each nonisolated $y\in R\cap V(F)$ add a star on $N_F(y)$ to $F[S\cap V(F)]$,
choosing an end of $P$ as centre if $y$ lies on $P\in\M$. In the resulting
multigraph $J$, $\M$ gives a maximum matching $M$ by Lemma~\ref{lem:lift}.
A cycle of length at most four in $J$ avoiding $2(r-1)$ edges of $M$ would
give a cycle in $F$ avoiding the corresponding paths, contradicting the choice
of $t$. If $r\ge2$, Lemma~\ref{lem:matching} gives a set $A$ with degree sum in $J$
strictly below the bound in~\eqref{eq:upper}. Bounding the number of edges from $A$
to each $C\in\C$ gives the reverse inequality in Corollary~\ref{cor:one}.
Thus $t=k-1$ and $F$ is a forest. If $|S\cap V(F)|=4$, then $F$ is a path
of order four. Replacing a vertex of a cycle in $\C$ by an end $x$ of $F$
forces $d_G(x)\ge2k$, whereas $d_G(x)\le1+2t$. If $|S\cap V(F)|\ge5$,
all but one edge of $F$ have a common end. Replacing a high vertex $b$ of
a quadrilateral in $\C$ by a leaf of $F$ gives $d_G(b)\le1+2t=2k-1$.
\section{Notation and degree sums}\label{sec:setup}

Let $\nu(G)$ denote the matching number of $G$ and $V(M)$ the set of vertices
covered by a matching $M$. Write $\sigma_G(A)=\sum_{v\in A}d_G(v)$.
For disjoint vertex sets $A,B$ let $e_G(A,B)$ count the edges between them
with multiplicity. Let $d_G(v,B)=e_G(\{v\},B)$ for $v\notin B$. We omit the subscript
when the graph is clear and write a subgraph for its vertex set.

We list the vertices of a cycle $C$ in cyclic order without repeating the first.
An arc of $C$ is a subpath of $C$, open if both ends are omitted.
The neighbours of $x$ on $C$ form $N_G(x)\cap V(C)$. For $y\in V(C)$,
the two neighbours of $y$ \emph{along} $C$ form $N_C(y)$.

Fix $S\subseteq V(G)$. Write $\ep P$ for the set of ends of a path $P$. Thus $P$ is an $S$-path if and only if
$V(P)\cap S=\ep P$ and $|\ep P|=2$. For $P$ disjoint from $C$ let $h_C(P)=e(\ep P,C)$.
\begin{observation}\label{obs:pair}
Let $C$ be a cycle of $G$ and let $\mathcal Q$ be a family of disjoint $S$-paths
in $G-V(C)$. If $U\subseteq V(G)\setminus(V(C)\cup V(\mathcal Q))$ and
$A=U\cup\bigcup_{P\in\mathcal Q}\ep P$, then
\begin{equation}\label{eq:pairs}
 2|A|-e(A,C)=\sum_{P\in\mathcal Q}(4-h_C(P))+
                  \sum_{z\in U}(2-d(z,C)).
\end{equation}
\end{observation}

For a family $\C$ of $t<k$ disjoint cycles let $r=k-t$, $F=G-V(\C)$,
$S_F=S\cap V(F)$ and $R_F=R\cap V(F)$, where $R=V(G)\setminus S$. Write
$a_C=|S\cap V(C)|$, $b_C=|R\cap V(C)|$ and $\beta_C=a_C-b_C-2$ for any cycle $C$.
If $R$ is independent, $a_C\ge2$, $b_C\le a_C$ and every $S$-path has length
one or two. A cycle is \emph{alternating} if its vertices alternate between
$S$ and $R$. For $C\in\C$ and $A\subseteq S_F$ let $\tau_C(A)=2|A|-e(A,C)-\beta_C$.

\begin{lemma}\label{lem:sum}
Suppose that $f_k(G,S)\ge2k$. Let $A\subseteq S_F$ and $X=S_F\setminus A$. Then
\begin{equation}\label{eq:sum}
 2r+\sum_{C\in\C}\tau_C(A)
 \le |X|-(2r-1)|A|+\sigma_F(A)-|R_F|.
\end{equation}
If, in addition, $r=1$, $F$ is a forest with $p(F)$ components and $R_F$ is independent, then
\begin{equation}\label{eq:tree}
 2+\sum_{C\in\C}\tau_C(A)
 \le e(F[S_F])-p(F)+\sum_{v\in X}(2-d_F(v)).
\end{equation}
Equality in either bound gives $f_k(G,S)=2k$, $d_G(v)\ge2k$ on $S\setminus A$
and $d_G(v)\le2k$ on $A$.
\end{lemma}
\begin{proof}
In $f_k(G,S)$ omit the summands for $v\in S\setminus A$ and use
$(2k-d_G(v))^+\ge2k-d_G(v)$ for $v\in A$. Since $\sigma_G(A)=\sigma_F(A)+\sum_{C\in\C}e(A,C)$
and $a_C-b_C+e(A,C)=2+2|A|-\tau_C(A)$,
\[
 2k\le f_k(G,S)\le |X|+(1-2k)|A|+\sigma_F(A)-|R_F|
             +\sum_{C\in\C}(2+2|A|-\tau_C(A)).
\]
Rearranging gives~\eqref{eq:sum}. Equality requires $f_k(G,S)=2k$,
$(2k-d_G(v))^+=0$ for $v\in S\setminus A$ and $(2k-d_G(v))^+=2k-d_G(v)$
for $v\in A$. If $R_F$ is independent, $\sigma_F(S_F)$ counts each edge
of $F[S_F]$ twice and each edge from $S_F$ to $R_F$ once. For a forest $F$,
substituting $\sigma_F(A)=|F|-p(F)+e(F[S_F])-\sigma_F(X)$ in~\eqref{eq:sum}
with $r=1$ gives~\eqref{eq:tree}.
\end{proof}

\begin{figure}[htbp]\centering\small
\begin{tikzpicture}[x=1cm,y=.88cm,n/.style={circle,fill,inner sep=1.7pt},
 o/.style={circle,draw,fill=white,inner sep=1.85pt}]
\draw (0,0)--(1.3,.52)--(2.6,0) (1.3,.52)--(1.3,1.58);
\node[n,label=below:$u$] at (0,0) {};
\node[n,label=below:$v$] at (2.6,0) {};
\node[n,label=above:$u_y$] at (1.3,1.58) {};
\node[o,label=below:$y$] at (1.3,.52) {};
\draw[->] (3.1,.73)--(4.15,.73);
\draw[thick] (4.7,0)--(6,1.58)--(7.3,0);
\node[n,label=below:$u$] at (4.7,0) {};
\node[n,label=below:$v$] at (7.3,0) {};
\node[n,label=above:$u_y$] at (6,1.58) {};
\draw[->] (7.85,.73)--(8.9,.73);
\draw[thick] (9.4,0)--(10.7,.52)--(12,0);
\node[n,label=below:$u$] at (9.4,0) {};
\node[n,label=below:$v$] at (12,0) {};
\node[o,label=below:$y$] at (10.7,.52) {};
\node at (1.3,-.94) {$F$};
\node at (6,-.94) {$J$};
\node at (10.7,-.94) {$F$};
\end{tikzpicture}
\caption{The subpath $u\,u_y\,v$ of $D$ in $J$ is replaced by the path $uyv$ in $F$.}
\label{fig:stars}
\end{figure}
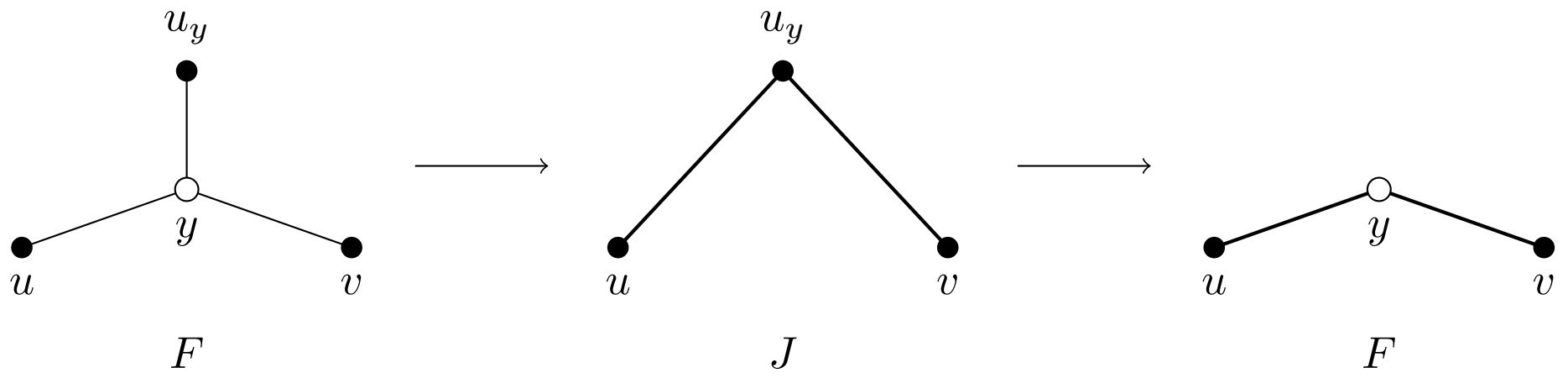

We extend the suppression of vertices of degree two in~\cite{kky}.
Suppose that $R_F$ is independent. Let $\M$ be a maximum family of disjoint
$S$-paths in $F$ and $m=|\M|$. For each nonisolated $y\in R_F$ choose
$u_y\in N_F(y)$ with $u_y\in\{u,v\}$ if $uyv\in\M$. Form $J$ from $F[S_F]$
by adding a star on each such $N_F(y)$ with centre $u_y$, retaining parallel edges.
Each $uv\in\M$ gives the edge $uv$ of $F[S_F]$, and each $uyv\in\M$ gives
the edge $uv$ of the star for $y$. These edges form a matching $M$ in $J$
with $V(M)=S_F\cap V(\M)$. A subgraph \emph{meets} an edge if it contains an end of the edge.
\begin{lemma}\label{lem:lift}
We have $\nu(J)=m$ and, for every $A\subseteq S_F$,
\begin{equation}\label{eq:star}
 \sigma_F(A)-|R_F|\le\sigma_J(A).
\end{equation}
Disjoint paths and cycles in $J$, including $2$-cycles, give disjoint paths
and cycles in $F$ with the same path ends. If a path or cycle $D$ in $J$ gives $D'$ in $F$,
then $V(D')\cap S\subseteq V(D)$. If $D'$ meets $P\in\M$, then $D$ meets
the edge of $M$ joining the ends of $P$.
\end{lemma}
\begin{proof}
Both degree sums count each edge of $F[S_F]$ once per end in $A$.
For each nonisolated $y\in R_F$ let $d=d_F(y,A)$. The edges at $y$ contribute
$d$ to $\sigma_F(A)$. The star for $y$ contributes $d$ to $\sigma_J(A)$ if $u_y\notin A$,
and $(d_F(y)-1)+(d-1)$ otherwise, counting first the centre and then the leaves
in $A$. Since $d_F(y)-2\ge-1$, summing over $y$ gives~\eqref{eq:star}.

Keep all edges of $F[S_F]$ used by the given paths and cycles in $J$.
At most one member $D$ uses the star for $y$, since all its edges meet $u_y$.
If $D$ uses just one such edge $uv$, replace it by $uyv$. If $D$ uses two,
replace $u\,u_y\,v$ by $uyv$ (Figure~\ref{fig:stars}). Distinct stars introduce
distinct vertices of $R_F$, preserving disjointness and path ends. A $2$-cycle
gives a triangle if one edge lies in $F[S_F]$ and a quadrilateral otherwise.

If $D'$ contains an end of $P\in\M$, so does $D$. If $D'$ contains the
internal vertex $y$ of $P$, then $D$ uses an edge of the star for $y$,
so $u_y\in V(D)\cap\ep P$ by our choice of centre. Every matching in $J$
gives disjoint $S$-paths in $F$, whence $\nu(J)\le m=|M|$.
\end{proof}

\begin{observation}\label{obs:arcs}
Let $C$ be a cycle of $G$ and let $B_1,B_2$ be disjoint trees in $G-V(C)$.
Mark at least four edges from $B_1$ to $C$ and at least three from $B_2$ to $C$.
Unless some $q\in V(C)$ is incident with all but at most one marked edge
from each $B_i$, there are disjoint arcs $L_1,L_2$ of $C$ such that, for $i=1,2$,
two marked edges from $B_i$ to $C$ form a cycle with $L_i$ and a path in $B_i$.
The paths and arcs may have length zero.
\end{observation}
\begin{proof}
Suppose that no such arcs exist. If two marked edges from one tree,
say $B_1$, end at $q\in V(C)$, they form a cycle with the path in $B_1$
joining their other ends. At most one marked edge joins $B_2$ to $C-q$,
since two would form a disjoint cycle with the paths joining their ends
in $B_2$ and $C-q$. Thus at least two marked edges from $B_2$ end at $q$.
By symmetry at most one marked edge joins $B_1$ to $C-q$.

Otherwise the marked edges from each $B_i$ have distinct ends on $C$.
Let $X_i$ consist of four such ends for $i=1$ and three for $i=2$.
Each vertex of $X_2$ lies on at most two of the four closed arcs of $C$
between successive vertices of $X_1$. Thus one such arc $L_1$ contains
at most one vertex of $X_2$ since $2|X_2|<2|X_1|$. Two vertices of $X_2$
bound an arc $L_2$ in $C-V(L_1)$, a contradiction.
\end{proof}

If the marked edges from $B_1$ meet at most two vertices of $B_1$, no
vertex of $C$ receives three of them, so the exception cannot occur. In particular,
if two vertices outside a quadrilateral $C$ send at least seven edges to $C$,
they form disjoint triangles with opposite edges of $C$, since both arcs
of $C$ have positive length.

Let $R$ be independent and let a cycle $C$, an $S$-path $P$ and $z\in S$
be disjoint. If $h_C(P),d(z,C)\ge3$ and $h_C(P)+d(z,C)\ge7$, mark the edges from
$\ep P\cup\{z\}$ to $C$. Apply Observation~\ref{obs:arcs} to $P,\{z\}$, taking a tree
with at least four marked edges as $B_1$. The arc of $C$ in the cycle through
$z$ contains an edge and hence a vertex of $S$. Thus this cycle uses at most
$a_C+1$ vertices of $S$ and the cycle meeting $P$ at most $2+(a_C-1)$.
\begin{observation}\label{obs:shorten}
Let $R$ be independent, $C$ a cycle with $a_C\le4$ and $x\in S\setminus V(C)$.
\begin{enumerate}
\item\label{arc:short} If $|C|\ge4$ and $d(x,C)\ge3$, some arc of $C$
between two neighbours of $x$ forms with $x$ a shorter cycle containing
at most $a_C$ vertices of $S$.
\item\label{arc:free} If an open arc of $C$ between two neighbours $u,v$
of $x$ contains at least two vertices of $S$, it contains an $S$-path.
The other $(u,v)$-arc of $C$ and the edges $xu,xv$ form a shorter cycle
with at most $a_C-1$ vertices of $S$.
\end{enumerate}
\end{observation}
\begin{proof}
For \partref{arc:short}, a shortest arc $L$ of $C$ between two neighbours
of $x$ has length at most $\lfloor|C|/3\rfloor\le2$ since $|C|\le2a_C\le8$.
Joining $x$ to the ends of $L$ gives a cycle of length at most
$\lfloor|C|/3\rfloor+2<|C|$. If $a_C=4$, then $|V(L)|+1\le4$. If $a_C=3$,
$L$ meets $S$ at most twice, since $L$ has length two only if $C$ is an
alternating $6$-cycle. For $a_C=2$, $L$ is an edge of an alternating
quadrilateral, so exactly one end of $L$ lies in $S$.

For \partref{arc:free}, two successive vertices of $S$ on the open $(u,v)$-arc
of $C$ bound an $S$-path. The cycle through $x$ using the other arc of $C$
omits both vertices and adds only $x$.
\end{proof}

With $R,C,x$ as above, suppose that $a_C=3$ and every open arc of $C$
between two neighbours of $x$ meets $S$ at most once. If $x$ had two
neighbours in $R\cap V(C)$, one open arc of $C$ between them would contain
two vertices of $S$. If $y\in R\cap V(C)$ is adjacent to $x$, write
$S\cap V(C)=\{a,b,c\}$ with $N_C(y)=\{a,b\}$. The longer $(y,a)$-arc of $C$
contains $b,c$ in its interior, so $xa\notin E(G)$. Similarly $xb\notin E(G)$.
Hence $N_G(x)\cap V(C)\subseteq\{y,c\}$.

\begin{observation}\label{obs:counts}
For disjoint sets $A,B$ in a simple graph and $j\in\{1,2\}$,
\[
 je(A,B)\le\binom{j+1}{2}|A|+\sum_{v\in A}\binom{d(v,B)}{2},
\]
with equality if and only if $d(v,B)\in\{j,j+1\}$ for all $v\in A$.
\end{observation}
\begin{proof}
Sum $\binom{j+1}2+\binom d2-jd=(d-j)(d-j-1)/2\ge0$ over $v\in A$
with $d=d(v,B)$. Each pair of neighbours of $v$ in $B$ gives one
two-edge path through $v$, so the sum of $\binom d2$ counts each two-edge
path with ends in $B$ and internal vertex in $A$ once.
\end{proof}
\section{Matchings and short cycles}\label{sec:match}

Throughout this section $J$ is simple and $r\ge2$ is an integer.

\begin{lemma}\label{lem:small}
Let $M$ be a maximum matching of size $m\in\{2r,2r+1\}$ in a graph $J$
of order $s$. Suppose that every cycle of length at most four in $J$
meets at least $m-2r+3$ edges of $M$. Then $2e(J)<(2r-1)s+2r$.
\end{lemma}
\begin{proof}
Let $U=V(J)\setminus V(M)$ and $u=|U|=s-2m$. Since $M$ is maximum,
$U$ is independent. For distinct $e,f\in M$ at most one edge joins an end of $e$ to
an end of $f$, since two would give a triangle or quadrilateral meeting only
$e,f$ in $M$. Write $M=\{a_ib_i:1\le i\le m\}$ with $N_J(b_i)\cap U=\varnothing$.
Indeed, edges $xa_i,yb_i$ with $x,y\in U$ give a triangle meeting only
$a_ib_i$ in $M$ if $x=y$, and an $M$-augmenting path $xa_ib_iy$ if $x\ne y$.

For $1\le i\le m$ let $A_i=N_J(a_i)\cap U$. For $i\ne j$, two vertices of
$A_i\cap A_j$ would give a quadrilateral meeting only $a_ib_i,a_jb_j$ in $M$.
Thus $p=\sum_{x\in U}\binom{d_J(x)}2$ counts the pairs $\{i,j\}$ with $A_i\cap A_j\ne\varnothing$.
Let $d$ count all pairs of edges of $M$ with no edge joining them. Then
$e(J-U)=m+\binom m2-d$. By Observation~\ref{obs:counts} with $A=U$, $B=V(M)$ and $j=2$,
\begin{equation}\label{eq:count}
2e(J)=m^2+m-2d+2e_J(U,V(M))\le m^2+m+3u+p-2d.
\end{equation}
If $m=2r$, then $p\le\binom m2$ and~\eqref{eq:count} gives
$(2r-1)s+2r-2e(J)\ge m(m-3)/2+(m-4)u>0$.

Let $m=2r+1$. Any cycle of length at most four in $J$ meets at least
four edges of $M$, so $J$ is triangle-free. Of the $p$ pairs $\{i,j\}$ let $q$ count those with
an edge from $\{a_i,b_i\}$ to $\{a_j,b_j\}$. For such a pair take $x\in A_i\cap A_j$.
Only $b_ib_j$ can join the two sets. Any other edge gives a triangle or quadrilateral through $a_i x a_j$ meeting only
$a_ib_i,a_jb_j$ in $M$. Each $y\in A_i\setminus\{x\}$ gives an $M$-augmenting
path $ya_ib_ib_ja_jx$. Thus $A_i=A_j=\{x\}$ by symmetry.

For $x\in U$ let $H_x=J[\{b_i:A_i=\{x\}\}]$, $g_x=|H_x|$ and $q_x=e(H_x)$.
Then $q=\sum_{x\in U}q_x$. The other $p-q$ pairs are counted by $d$, so
$p-2d\le q-d$. Each nonedge $b_ib_j$ of $H_x$ gives a pair counted by $d$,
as only $b_ib_j$ could join $a_ib_i$ to $a_jb_j$. The graphs $H_x$ are disjoint,
so $d\ge\sum_{x\in U}(\binom{g_x}2-q_x)$. Since $H_x$ is triangle-free,
$q_x\le g_x^2/4$ by Mantel's theorem~\cite{mantel}. Hence
\[
 p-2d\le q-d\le\sum_{x\in U}\left(2q_x-\binom{g_x}{2}\right)
 \le\sum_{x\in U}g_x/2\le m/2.
\]
By~\eqref{eq:count}, $(2r-1)s+2r-2e(J)\ge
m^2-4m-1-m/2+(m-5)u>0$ since $m\ge5$.
\end{proof}

\begin{lemma}\label{lem:matching}
Let $J$ be a graph with $c(J)<r$ and let $M$ be a maximum matching
in $J$ of size $m\ge2r$. Suppose that every cycle of length at most four
in $J$ meets at least $m-2r+3$ edges of $M$. Then there is a set
$A\subseteq V(J)$ such that
\begin{equation}\label{eq:upper}
 \sigma_J(A)<(2r-1)|A|+2r-|V(J)\setminus A|
\end{equation}
and $A$ has one of the following properties.
\begin{enumerate}
\item\label{part:all} $A=V(J)$.
\item\label{part:proper} $A\subsetneq V(J)$, $m\ge2r+2$, $\nu(J[A])\ge2$
and the set $I$ of isolated vertices of $J[A]$ satisfies
$|I\cap V(M)|+\min\{1,|I\setminus V(M)|\}<\nu(J[A])$.
\end{enumerate}
\end{lemma}
\begin{proof}
Let $s=|J|$. We may assume that
\begin{equation}\label{eq:all}
 2e(J)\ge(2r-1)s+2r,
\end{equation}
since otherwise $A=V(J)$ satisfies~\eqref{eq:upper}. By Lemma~\ref{lem:small},
$m\ge2r+2$. As no cycle of length at most four can meet five edges of a matching,
$J$ has no such cycle.
\casehead{Case 1. $r\ge3$}
Successively delete the vertices of a shortest cycle in the remaining
graph until a forest $J_0$ remains. The cycles $C_1,\ldots,C_h$ in order
of deletion are chordless, with $h\le c(J)<r$ and $\ell_j=|C_j|\ge5$.
Each vertex $v$ left after deleting $C_j$ has at most one neighbour on
$C_j$. Otherwise $v$ and a shortest arc of $C_j$ between two neighbours
of $v$ give a cycle of length at most $\lfloor \ell_j/2\rfloor+2<\ell_j$.

Let $\ell=\sum_{j=1}^h\ell_j$, let $A$ be the set of nonisolated vertices of $J_0$
and let $a=|A|$, $i=|J_0|-a$. Write $c$ for the number of components of $J[A]$.
At most $(j-1)\ell_j$ edges join $C_j$ to earlier cycles, so counting $C_j$
itself gives at most $j\ell_j\le(r-1)\ell_j$ edges. Each vertex of $J_0$ has at most
$r-1$ neighbours on the deleted cycles. Thus $e(J)\le(r-1)s+a-c$.
Since $s=\ell+a+i$, \eqref{eq:all} gives
\begin{equation}\label{eq:forestsize}
 a\ge \ell+i+2c+2r.
\end{equation}
If $\nu(J[A])\ge2$, then $I=\varnothing$ and $\sigma_J(A)\le2(a-c)+(r-1)a$.
By~\eqref{eq:forestsize} the right side of~\eqref{eq:upper} exceeds this bound by
$(r-2)a+2r-\ell-i+2c>0$. Hence $A\ne V(J)$ by~\eqref{eq:all}.

Otherwise $J[A]$ is a nonempty forest without isolated vertices and has
matching number one. Thus it is a star with $z=a-1>\ell$ leaves by~\eqref{eq:forestsize}. Each vertex of a deleted cycle has at most one
neighbour among the leaves, as two would form a quadrilateral with that
vertex and the centre. Thus $e(J)\le(r-1)\ell+\ell+(r-1)(i+1)+z$, counting
at most $r-1$ edges from the centre and each isolated vertex to the deleted
cycles. Hence $2e(J)-(2r-1)s\le \ell-(2r-3)z-i-1<0$, contrary to~\eqref{eq:all}.

\casehead{Case 2. $r=2$}
Since $c(J)<2$, Lov\'asz's characterization~\cite{lov} (see also~\cite{kky})
gives a set $X$ of $x\le3$ vertices meeting every cycle of $J$.
Let $A_0=V(J)\setminus X$ and $a_0=|A_0|$. The forest $J[A_0]$ has, say,
$c$ components, including $i$ isolated vertices. At most $x$ edges of $M$
meet $X$, so at least $m-x\ge3$ lie in $J[A_0]$. Hence $c\ge i+1$.

By Observation~\ref{obs:counts} with $A=A_0$, $B=X$ and $j=1$,
$e_J(A_0,X)\le a_0+\sum_{v\in A_0}\binom{d_J(v,X)}2\le a_0+\binom x2$,
since two vertices of $X$ with two common neighbours in $A_0$ would
give a quadrilateral in $J$.
Substituting in $\sigma_J(A_0)=2(a_0-c)+e_J(A_0,X)$ gives
\begin{equation}\label{eq:fvs}
 3a_0+4-x-\sigma_J(A_0)\ge2c+4-x-\binom x2\ge2c-2\ge2i.
\end{equation}

Suppose that the left side of~\eqref{eq:fvs} is zero. Then $x=3$, $c=1$
and $e_J(A_0,X)=a_0+3$. By equality in Observation~\ref{obs:counts},
each vertex of $A_0$ has one or two neighbours in $X$, and exactly three
have two. For $v\in A_0$, the sets $N_J(w)\cap X$ with
$w\in\{v\}\cup N_{J[A_0]}(v)$ are nonempty and pairwise disjoint, since
$J$ has no triangle or quadrilateral. Hence $d_{J[A_0]}(v)+d_J(v,X)\le3$.
Thus $J[A_0]$ is a path, yet all three vertices with two neighbours in $X$ are leaves, a contradiction.

Thus $A_0$ satisfies~\eqref{eq:upper}. To obtain \partref{part:proper},
let $I_0$ be the set of isolated vertices of $J[A_0]$ and let
$b=|I_0\cap V(M)|+\min\{1,|I_0\setminus V(M)|\}$. Since $M$ matches
$I_0\cap V(M)$ into $X$, $b\le\min\{i,4\}$. Delete $d=(b-2)^+$ vertices of
$I_0\cap V(M)$ from $A_0$ to obtain $A$. This is possible since
$|I_0\cap V(M)|\ge b-1$. Then $E(J[A])=E(J[A_0])$ and $I=I_0\cap A$. Hence
$|I\cap V(M)|+\min\{1,|I\setminus V(M)|\}=b-d\le2<m-x\le\nu(J[A])$.
Each deletion reduces the two sides of~\eqref{eq:upper} by $d_J(v)\ge1$ and four,
respectively, where $v$ is the deleted vertex. If $d>0$, then $d\le\min\{i-2,2\}\le i/2$,
so the difference remains at least $2i-3d>0$ by~\eqref{eq:fvs}.
\end{proof}

\section{A cycle and a forest}\label{sec:trees}
\begin{lemma}\label{lem:tree}
Let $T$ be a forest in $G$, $C$ a cycle in $G-V(T)$ and $Y\subseteq V(T)$.
Let $s=|Y|$ and let $j$ count the components of $T$ meeting $Y$.
Suppose that $e(Y,C)>\max\{3j,2j+4\}$ and the union of $T$, $C$ and all edges
joining $Y$ to $C$ contains no two disjoint cycles. Then at least one of the following holds.
\begin{enumerate}
\item\label{part:universal} $e(Y,C)\le s+j$, or $e(Y,C)=s+j+1$ and $Y\subseteq N_G(q)$ for some $q\in V(C)$.
\item\label{part:centre} For some $p\in V(T)$, $e(Y\cap V(B),C)\le2$ for each component $B$ of $T-p$.
\end{enumerate}
\end{lemma}
\begin{proof}
Count only edges from $Y$ to $C$. Suppose that disjoint subtrees $B_1,B_2$
of $T$ send at least four and three such edges to $C$, respectively.
Mark these edges. Since there are no two disjoint cycles, Observation~\ref{obs:arcs}
gives a vertex $q$ of $C$ with at least two neighbours in each $Y\cap V(B_i)$.
The path in $B_i$ joining two such neighbours forms a cycle with $q$.
Any subtree disjoint from $B_i$ sends at most one edge to $C-q$, since
two would give a disjoint cycle.

As $e(Y,C)>3j$, some component $T_0$ of $T$ sends at least four edges to $C$.
If another component $T_1$ sends at least three, take $B_1=T_0$, $B_2=T_1$.
Each component of $T$ avoids $T_0$ or $T_1$, so $e(Y,C-q)\le j$ and
$e(Y,C)\le s+j$, proving \partref{part:universal}.

Otherwise $e(Y\cap V(T_0),C)\ge e(Y,C)-2(j-1)\ge7$. Suppose that
\partref{part:centre} fails. For each $v\in V(T_0)$ some component of $T_0-v$
sends at least three edges to $C$. Choose one such component and direct
an arc from $v$ to its unique neighbour in that component. Since every vertex
has outdegree one and $T_0$ is a tree, some edge $vw$ is directed both ways.

The two components of $T_0-vw$ each send at least three edges to $C$ and
one sends at least four. Taking them as $B_1,B_2$ gives $q$ as above.
Each of the at most $j+1$ components of $T-vw$ meeting $Y$ sends at most one
edge to $C-q$. Hence $e(Y,C)\le d(q,Y)+j+1\le s+j+1$, with equality only if $Y\subseteq N_G(q)$.
\end{proof}

For a related count at the two end edges of a path, see~\cite{kky}.
\begin{lemma}\label{lem:p4}
Let $D$ consist of a path $P=v_1v_2v_3v_4$, a cycle $C$ of length
$\ell\in\{3,4\}$ disjoint from $P$, and $10-\ell$ edges joining $P$ to $C$.
Suppose that $D$ has no two disjoint cycles and that $D-V(C')$ has no
two disjoint edges for any cycle $C'$ of $D$ shorter than $C$.
If $\ell=4$, suppose also that no vertex of $P$ has consecutive neighbours
on $C$. Then each end of $P$ has at most two neighbours on $C$.
Label $P$ so that $e_D(\{v_1,v_2\},C)\ge e_D(\{v_3,v_4\},C)$. Then
$d_D(v_1,C)=2$. For each $x\in\{v_1,v_2\}$ let $y$ be the other vertex.
There is a neighbour $z$ of $y$ on $C$ such that replacing $z$ by $x$ on $C$
gives an $\ell$-cycle $C_x$ with $yz,v_3v_4\in E(D-V(C_x))$.
\end{lemma}
\begin{proof}
Let $A_1=\{v_1,v_2\}$ and $A_2=\{v_3,v_4\}$.
Suppose that $\ell=3$. If an end $x$ of $P$ has three neighbours on $C$, two
of the four edges from $P-x$ to $C$ end at some $q\in V(C)$. They form
a cycle with the path in $P-x$ joining their other ends, disjoint from
the triangle on $\{x\}\cup V(C-q)$.

Of the seven edges from $P$ to $C$, at least four meet $A_1$. If exactly four
do, Observation~\ref{obs:arcs} applied to $P[A_1],P[A_2]$ gives two disjoint cycles,
as no vertex of $C$ has three neighbours in $A_1$. Thus $e_D(A_1,C)\ge5$.
As $d_D(v_1,C)\le2$, we may write $C=abc$ with $v_1$ adjacent to $a,b$
and $v_2$ to $a,b,c$. Deleting $v_1ab$ leaves $v_2c,v_3v_4$, and deleting
$v_2bc$ leaves $v_1a,v_3v_4$.

Now suppose that $\ell=4$. Each vertex of $P$ has at most two neighbours
on $C$, and any two are opposite on $C$. For $i=1,2$ the vertices of $A_i$ have no
common neighbour $z$ on $C$, since deleting the triangle on $A_i\cup\{z\}$
leaves the edge of $P[A_{3-i}]$ and an edge of $C-z$.

Suppose that $e_D(A_1,C)=e_D(A_2,C)=3$. For $i=1,2$ write $A_i=\{x_i,y_i\}$
so that $x_i$ has a unique neighbour $q_i$ on $C$. Then $y_i$ is adjacent to both
neighbours of $q_i$ along $C$. If $q_1\ne q_2$, a perfect matching
$\{q_1w_1,q_2w_2\}$ of $C$ matches $q_1,q_2$ to the remaining vertices,
giving disjoint cycles $x_1q_1w_1y_1,x_2q_2w_2y_2$. Thus $q_1=q_2=q$.

Write $C=qarb$. If $v_2,v_3$ are both adjacent to $a,b$, deleting $v_2v_3a$
leaves $v_1q,rb$. If both are adjacent to $q$, deleting $v_2v_3q$ leaves
$v_1a,v_4b$. Otherwise, up to reversal of $P$, $v_1,v_3$ are adjacent to
$a,b$ and $v_2,v_4$ to $q$, giving disjoint cycles $v_1arb,v_2v_3v_4q$.

Thus $e_D(A_1,C)=4$ since $e_D(A_1,C)+e_D(A_2,C)=6$. For $x\in A_1$ let $y$ be the other vertex of $A_1$. The neighbours of $x$ and $y$ on $C$ form distinct
opposite pairs. For any neighbour $z$ of $y$ on $C$, $x$ is adjacent to both
neighbours of $z$ along $C$. Hence $x$ can replace $z$, leaving $yz,v_3v_4$.
\end{proof}

\Needspace{8\baselineskip}\section{Disjoint cycles and \texorpdfstring{$S$}{S}-paths}\label{sec:start}

\begin{lemma}\label{lem:start}
Let $k\ge2$ be an integer and let $S\subseteq V(G)$ be such that $R=V(G)\setminus S$
is independent. Suppose that $|S|\ge3k+1$, $|R|\le|S|-2k$ and $d_G(v)\ge2k$
for every $v\in S$. Then $G$ contains $t$ cycles and $m$ $S$-paths, all
pairwise disjoint, such that $2t+m\ge2k$ and each cycle contains at most
three vertices of $S$.
\end{lemma}
\begin{proof}
Let $\C$ be a family of $t$ disjoint cycles with $a_C\le3$ for each $C\in\C$,
and $\M$ a family of $m$ disjoint $S$-paths in $G-V(\C)$. Let
$U=S\setminus V(\C\cup\M)$, $W=R\setminus V(\C\cup\M)$, $u=|U|$, $w=|W|$
and $b=2t+m$. Choose $\C,\M$ to maximize $b$, then $u$ for fixed $b$,
then $t$ for fixed $b,u$. Subject to these choices minimize $|V(\C)|$.

Suppose that $\eta=2k-b\ge1$. Let $m_1$ count the one-edge paths in $\M$.
Each of the other $m-m_1$ paths has one internal vertex in $R$.
Substituting $|S|=u+2m+\sum_{C\in\C}a_C$ and $|R|=w+m-m_1+\sum_{C\in\C}b_C$
in $|R|\le|S|-2k$ gives
\begin{equation}\label{eq:orderbound}
 w\le u+m_1-\eta+\sum_{C\in\C}\beta_C.
\end{equation}

\casehead{Case 1. $u\ge2$}
By maximality of $b$, $G[U\cup W]$ has no $S$-path. Thus $U$ is independent
and no two vertices of $U$ have a common neighbour in $W$. Also $d(x,P)\le1$
for $x\in U$, $P\in\M$. Otherwise $x$ and the subpath of $P$ between two
neighbours of $x$ form a cycle with at most three vertices of $S$ that
can replace $P$ and increase $b$.

For distinct $x,y\in U$ and $C\in\C$ we claim that $d(x,C)+d(y,C)\le4$.
Suppose that $d(x,C)\ge3$, say. If $|C|\ge4$, Observation~\ref{obs:shorten}\partref{arc:short}
gives a shorter cycle through $x$ using at most $a_C$ vertices of $S$.
Replacing $C$ by this cycle preserves $b,t$ and either increases $u$ or
preserves $u$ and decreases $|V(\C)|$. Thus $C$ is a triangle. If $y$ has
a neighbour $v\in S\cap V(C)$, we can replace $v$ on $C$ by $x$ and add $yv$
to $\M$, increasing $b$. Hence $d(y,C)\le1$. Summing over all pairs in $U$
gives $(u-1)e(U,C)\le4\binom u2$ and hence $e(U,C)\le2u$.
As $U$ is independent and $d_G(x)+d_G(y)\ge4k$ for distinct $x,y\in U$,
\begin{equation}\label{eq:start-free}
 d(x,W)+d(y,W)\ge4k-4t-2m=2\eta.
\end{equation}

Let $a$ count the triangles of $\C$ in $G[S]$. Only these triangles have
$\beta_C=1$, so $w\le u+a+m_1-\eta$ by~\eqref{eq:orderbound}. If $T$ is such a triangle
and $e(U,T)=2u$, then every $x\in U$ has two neighbours on $T$. Indeed, if $x$
has three, no other vertex of $U$ has a neighbour on $T$, giving $e(U,T)=3<2u$.
If $v\in V(T)$ is adjacent to $y\in U$ but not to $x\in U$, replacing $v$
by $x$ on $T$ and adding $yv$ to $\M$ increases $b$. Thus exactly one vertex
of $T$ has no neighbour in $U$. Similarly, if $P\in\M$ is an edge and
$e(U,P)=u$, all vertices of $U$ have the same neighbour on $P$, since
otherwise two disjoint edges from $U$ to $P$ could replace $P$.

Let $Z$ consist of the vertices with no neighbour in $U$ on these triangles
and edges. Replacing $z\in Z$ on its triangle or edge by any $x\in U$ preserves
$b,u,t,|V(\C)|$ and $W$ (compare~\cite{kkm17}). Any pair in $U\cup Z$ can be left uncovered. For $y\in U,z\in Z$ replace $z$
by a vertex of $U\setminus\{y\}$. For two vertices of $Z$ use distinct vertices of $U$.
Hence every pair satisfies~\eqref{eq:start-free} and has no common neighbour in $W$.
Thus the sets $N_G(v)\cap W$, $v\in U\cup Z$, are disjoint and at most one
is empty, giving $w\ge e(U,W)+|Z|-1$.

Let $\gamma=\sum_{C\in\C}(2u-e(U,C))+\sum_{P\in\M}(u-e(U,P))$.
All terms are nonnegative. Exactly $|Z|$ of the terms for the $a$ triangles
and $m_1$ edges vanish, so $\gamma\ge a+m_1-|Z|$. Since
$2ku\le\sigma_G(U)=bu-\gamma+e(U,W)$, we obtain
\[
 u+a+m_1-\eta\ge w\ge e(U,W)+|Z|-1
 \ge u\eta+\gamma+|Z|-1\ge u\eta+a+m_1-1 .
\]
Thus $(u+1)(\eta-1)\le0$, so $\eta=1$ and equality holds throughout.
In particular $\gamma=a+m_1-|Z|$. Since each vertex of $W$ has at most one
neighbour in $U\cup Z$, we have $e(Z,W)\le w-e(U,W)=|Z|-1$.
Hence some $z\in Z$ has no neighbour in $W$.

Replace $z$ by $x\in U$. Now $z$ has no neighbour in $W\cup(U\setminus\{x\})$
and at most one on each of the $m$ resulting paths. Since $d_G(z)\ge2k>2t+m$,
some cycle $T$ in the new family contains at least three neighbours of $z$.
As in the proof of~\eqref{eq:start-free}, $T$ is a triangle. Since $xz\notin E(G)$,
$x\notin V(T)$. Thus $T$ belongs to the original family $\C$.

Suppose that $yv\in E(G)$ for some $y\in U$ and $v\in S\cap V(T)$.
Starting with the original families, replace $z$ by a vertex of $U\setminus\{y\}$,
replace $v$ on $T$ by $z$ and add $yv$ to the path family. This increases $b$.
Hence $e(U,T)\le u$ and $2u-e(U,T)\ge u\ge2$. As at least $a+m_1-|Z|-1$
other terms in $\gamma$ are positive, $\gamma>a+m_1-|Z|$, a contradiction.

\casehead{Case 2. $u\le1$}
Substituting $2k=2t+m+\eta$ in $3k+1\le |S|\le u+2m+3t$ gives
\begin{equation}\label{eq:start-many}
 m\ge3\eta+2-2u\ge3.
\end{equation}
We use only the choices of $b,u,t$, in that order. Each new cycle must contain
at most three vertices of $S$. For distinct $P,Q\in\M$, a cycle in $G[V(P)\cup V(Q)\cup W]$
could replace $P,Q$ and increase $u$ at fixed $b$. For $C\in\C$, two disjoint cycles in $G[V(C)\cup V(P)\cup V(Q)]$ could replace $C,P,Q$ at fixed $b$.
They use at most $6\le a_C+4$ vertices of $S$, so either $u$ increases or $u$
stays fixed and $t$ increases. Two disjoint cycles in $G[V(C)\cup V(P)\cup U]$
could replace $C,P$ and increase $b$.
\par\smallskip\noindent\emph{Edges to triangles.}
Let $T\in\C$ be a triangle and $P,Q\in\M$ distinct. If $h_T(P)\ge5$
and $h_T(Q)\ge4$, the ends of $P$ have at least two common neighbours
on $T$ and those of $Q$ at least one. Thus we can close $Q$ and then $P$
through distinct vertices of $T$. If $h_T(P)=6$ and $h_T(Q)\ge3$, an end of $Q$ forms a triangle
with two neighbours on $T$, and the third vertex of $T$ closes $P$.
Both cases give two disjoint cycles replacing $T,P,Q$, a contradiction.

Let $\mathcal L$ be a family of $\lambda\ge3$ $S$-paths. Suppose that any two
belong to some $\M'$ for which $\C',\M'$ attain the same $b,u,t$ and $T\in\C'$. Then
\begin{equation}\label{eq:fourm}
 \sum_{P\in\mathcal L}h_T(P)\le4\lambda,\qquad
 \text{with equality only if $h_T(P)=4$ for all $P\in\mathcal L$.}
\end{equation}
Indeed, if some $h_T(P)$ is five or six, the sum is at most $5+3(\lambda-1)$
or $6+2(\lambda-1)$, respectively, both less than $4\lambda$.

Let $\A$ consist of the triangles $T\in\C$ in $G[S]$ with
$\sum_{P\in\M}h_T(P)=4m$. For $T\in\A$, \eqref{eq:fourm} gives $h_T(P)=4$
for every $P\in\M$. The ends of each $P$ have a common neighbour on $T$.
All these common neighbours coincide at one vertex $z_T$, since otherwise we could close two paths through distinct vertices of $T$.

Let $P_T=T-z_T$. For any $P\in\M$, the edges from $z_T$ to the ends of $P$
form a cycle with $P$. Replace $T$ by this cycle and $P$ by $P_T$ (Figure~\ref{fig:exchange}).
The new cycle meets $S$ in $\ep P\cup\{z_T\}$. Thus $b,u,t,U,W$ are unchanged,
although $|V(\C)|$ increases by one if $P$ has length two.

Let $\B=\M\cup\{P_T:T\in\A\}$, $a_0=|\A|$ and $\mu=|\B|=m+a_0$.
Any two paths of $\B$ belong to some $\M'$ with $b,u,t,U,W$ unchanged and
$\C\setminus\A\subseteq\C'$. To include $P_T$ and $Q\in\M$, use $P\in\M\setminus\{Q\}$
in the exchange. For $P_T,P_{T'}$ use distinct paths of $\M$ by~\eqref{eq:start-many}.
For each subsequent exchange choose such an $\M'$ containing the one or two
paths of $\B$ needed. The three exclusions above depend only on $b,u,t$.
\par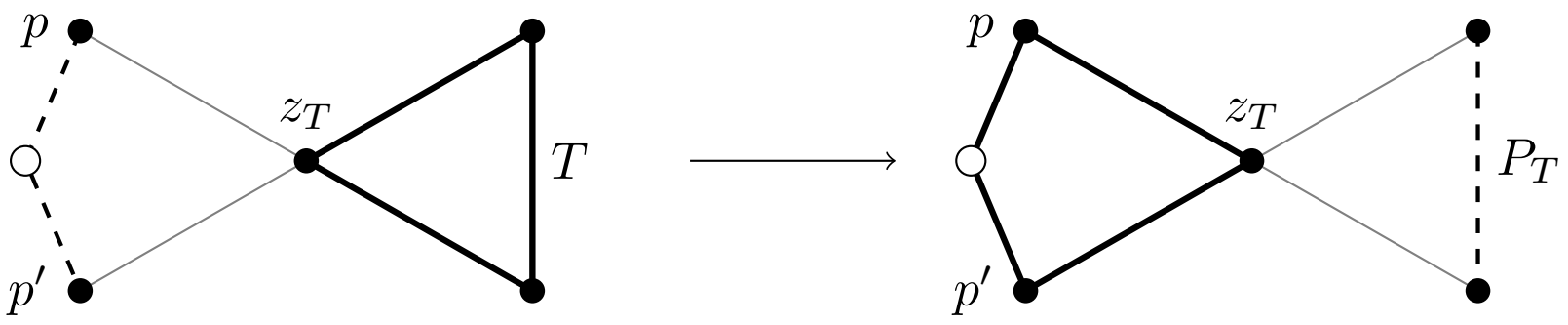
\begin{figure}[htbp]\centering\small
\begin{tikzpicture}[x=.93cm,y=.88cm,
 n/.style={circle,fill,inner sep=1.7pt},o/.style={circle,draw,fill=white,inner sep=2pt}]
 \draw[dashed,thick] (0,1)--(-.4,0)--(0,-1);
 \draw[thin,gray] (0,1)--(1.65,0)--(0,-1);
 \draw[very thick] (1.65,0)--(3.3,1)--(3.3,-1)--cycle;
 \node[n,label=left:$p$] at (0,1) {}; \node[n,label=left:$p'$] at (0,-1) {};
 \node[o] at (-.4,0) {};
 \node[n,label=above:$z_T$] at (1.65,0) {};
 \node[n] at (3.3,1) {}; \node[n] at (3.3,-1) {};
 \node[right] at (3.3,0) {$T$};
 \draw[->] (4.45,0)--(5.95,0);
 \draw[very thick] (6.9,1)--(6.5,0)--(6.9,-1)--(8.55,0)--cycle;
 \draw[thin,gray] (10.2,1)--(8.55,0)--(10.2,-1);
 \draw[dashed,thick] (10.2,1)--(10.2,-1);
 \node[n,label=left:$p$] at (6.9,1) {}; \node[n,label=left:$p'$] at (6.9,-1) {};
 \node[o] at (6.5,0) {};
 \node[n,label=above:$z_T$] at (8.55,0) {};
 \node[n] at (10.2,1) {}; \node[n] at (10.2,-1) {};
 \node[right] at (10.2,0) {$P_T$};
\end{tikzpicture}
\caption{The dashed path $P$ on the left has ends $p,p'$. The cycle formed
by $P,pz_T,p'z_T$ replaces $T$, and $P_T=T-z_T$ replaces $P$ in $\M$.}
\label{fig:exchange}
\end{figure}
\par\smallskip\noindent\emph{Edges to the remaining cycles.}
Let $Y=U\cup\bigcup_{P\in\B}\ep P$. For each $C\in\C\setminus\A$ we claim that
\begin{equation}\label{eq:start-rem}
 e(Y,C)\le4\mu+2u-\beta_C .
\end{equation}
Indeed, $C$ belongs to every such $\C'$, and $e(Y,C)=e(U,C)+\sum_{P\in\B}h_C(P)$ by~\eqref{eq:pairs}.

Suppose that $S\cap V(C)=\{v_1,v_2,v_3\}$. For $v\in Y$ every open arc of
$C$ between two neighbours of $v$ meets $S$ at most once. Otherwise
Observation~\ref{obs:shorten}\partref{arc:free} gives a cycle through $v$ using
at most two vertices of $S$ and a disjoint $S$-path on $C$. For $v\in U$
these can replace $C$ and increase $b$. For $v\in\ep P$ they can replace
$C,P$ and cover at most four vertices of $S$ instead of five, increasing $u$
at fixed $b$.

Let $y_{ij}$ be the internal vertex, if any, of the $(v_i,v_j)$-arc of $C$
avoiding the third vertex of $S\cap V(C)$. By the remark after
Observation~\ref{obs:shorten}, each $v\in Y$ has at most one neighbour in
$R\cap V(C)$ and $vy_{12}\in E(G)$ implies $N_G(v)\cap V(C)\subseteq\{y_{12},v_3\}$.
Thus $d(v,C)\le3$, with equality only if $v$ is adjacent to $v_1,v_2,v_3$.

Let $P\in\B$ have ends $p,p'$ and $h_C(P)\ge4$.
If $p,p'$ have a common neighbour $v_i$ in $S\cap V(C)$,
close $P$ through $v_i$. Otherwise at most three edges join $\ep P$ to $S\cap V(C)$,
so we may assume that $py_{12}\in E(G)$. At most two edges join $\ep P$ to
$R\cap V(C)$ and at most one joins $\ep P$ to $v_3$. As $p$ is adjacent to
neither $v_1$ nor $v_2$, we have $p'v_i\in E(G)$ for some $i\in\{1,2\}$.
Then $P$ and $py_{12}v_ip'$ form a cycle. We claim that for $P\in\B$,
\begin{equation}\label{eq:one}
 h_C(P)\ge5\quad\Longrightarrow\quad h_C(Q)\le3
 \quad\text{for all }Q\in\B\setminus\{P\}.
\end{equation}
Suppose that $h_C(P)\ge5$ and $h_C(Q)\ge4$ for distinct $P,Q\in\B$.
Close $Q$ to a cycle $D$ through $v_i$ and possibly $y_{ij}$ as above.
One end $p$ of $P$ is adjacent to $v_1,v_2,v_3$. The other end $p'$
has at least two neighbours on $C$ and cannot be adjacent to both
$v_i$ and $y_{ij}$ if $D$ uses $y_{ij}$. Thus $p'$ has a neighbour $z$
on $C$ outside $D$. If $z\in S$, close $P$ through $z$. If $z\in R$,
one of the two neighbours of $z$ along $C$, say $v_h$, lies outside $D$,
so $pv_hzp'$ closes $P$. The two disjoint cycles can replace $C,P,Q$,
a contradiction.

By~\eqref{eq:one}, $\sum_{P\in\B}h_C(P)\le\max\{4\mu,6+3(\mu-1)\}=4\mu$
since $\mu\ge3$. If $C$ is a triangle, equality would give $h_C(P)=4$ for
every $P\in\M$ by~\eqref{eq:fourm} with $\mathcal L=\B$, contrary to $C\notin\A$.
As $\beta_C\le0$ for $|C|\ge4$, this proves~\eqref{eq:start-rem} when $e(U,C)\le2u$.
If $e(U,C)>2u$, then $U=\{x\}$ and $x$ is adjacent to $v_1,v_2,v_3$.
If $h_C(P)\ge4$ for some $P\in\B$, close $P$ through $v_1$ and possibly
$y_{1j}$, say. The $(v_2,v_3)$-arc of $C$ avoiding $v_1$ forms a disjoint
cycle with $x$. Replacing $C,P$ by the two cycles increases $b$.
Thus $e(Y,C)\le3\mu+3\le4\mu+1$.

Let $a_C=2$. For a triangle $C$, \eqref{eq:fourm} gives
$e(Y,C)\le4\mu+3u\le4\mu+2u+1$. Otherwise $C$ is an
alternating quadrilateral and $\beta_C=-2$. Choose $P\in\B$ maximizing
$h=h_C(P)$. If $h\ge7$, the ends of $P$ form disjoint triangles with
opposite edges of $C$ by Observation~\ref{obs:arcs}. Replacing $C,P$
by these triangles increases $b$. Thus $h\le6$.

If $h_C(Q)\ge5$ for some $Q\in\B\setminus\{P\}$, close $Q$ through a
common neighbour $z$ of its ends on $C$. At least $h-2\ge3$ edges join
$\ep P$ to the three-vertex path $C-z$, so two end at the same or adjacent
vertices of $C-z$. These edges and the subpaths joining their ends on $P$
and $C-z$ give a disjoint cycle using at most one vertex of $S$ on $C$,
a contradiction.

If $h\le4$, then $e(Y,C)\le4\mu+4u$. If $h\ge5$, each $x\in U$ has at
most two neighbours on $C$, since otherwise Observation~\ref{obs:arcs} applied
to $P$ and $\{x\}$ gives two disjoint cycles using at most $a_C+1=3$ vertices
of $S$ each, increasing $b$. Thus $e(Y,C)\le6+4(\mu-1)+2u$ in this case.
Both bounds imply~\eqref{eq:start-rem} since $u\le1$.

\smallskip\noindent\emph{The degree sum on $Y$.}
Let $H=G[U\cup V(\B)]$. Let $\ell_W$ be the number of two-edge paths with
both ends in $Y$ and internal vertex in $W$. Each such path is determined by
its internal vertex and an unordered pair of its neighbours in $Y$. By Observation~\ref{obs:counts} with
$A=W$, $B=Y$ and $j=1$, $e(Y,W)\le w+\sum_{v\in W}\binom{d(v,Y)}2=w+\ell_W$.

Fix distinct $P,Q\in\B$ and choose $\M'$ containing both. No vertex $v\in W$
has two neighbours on $P$, since $v$ and the subpath of $P$ joining them
would form a cycle in place of $P$, increasing $b$. The same holds for $Q$.
An edge joining $P$ to $Q$ may meet an internal vertex of either path.
A two-edge $(P,Q)$-path through $W$ joins $\ep P$ to $\ep Q$ since $R$ is independent.

Take two distinct $(P,Q)$-paths of these types, with ends $p_i\in V(P)$ and
$q_i\in V(Q)$ for $i=1,2$. A common internal vertex in $W$ would have two
neighbours on $P$ or $Q$. Hence the paths form a cycle with the $(p_1,p_2)$-subpath
of $P$ and the $(q_1,q_2)$-subpath of $Q$. If both subpaths are trivial, at
least one joining path has length two since $G$ is simple. If either subpath
is proper, the cycle omits an end of $P$ or $Q$ and uses at most three vertices
of $S$. Replacing $P,Q$ by the cycle would preserve $b$ and increase $u$.
For any two such paths, $\{p_1,p_2\}=\ep P$ and $\{q_1,q_2\}=\ep Q$.
A third joining path would share an end on $P$ with one of the first two.

For $x\in U$ there is at most one $(x,P)$-path with all internal vertices in $W$.
Two such paths would have disjoint interiors and form a cycle $D$ with a
subpath of $P$. Since $V(D)\cap S\subseteq\{x\}\cup\ep P$, replacing $P$ by $D$
would increase $b$. Since $u\le1$ and no vertex of $W$ has two neighbours on
the same path in $\B$, the ends of each path counted by $\ell_W$ determine
a unique pair $\{P,Q\}$ of paths in $\B$ or a pair $(x,P)\in U\times\B$.

In $\sigma_H(Y)+\ell_W$ each joining edge counts once per end in $Y$,
and each two-edge path with ends in $Y$ and internal vertex in $W$ counts once. Thus the paths joining
$P$ to $Q$ contribute at most four to this sum, and those joining $x$ to $P$
at most two. Each $P\in\B$ contributes two to $\sigma_H(Y)$, one for each end.
If $P$ has length two, its ends are nonadjacent, since otherwise a triangle
could replace $P$ and increase $b$. Hence $\sigma_H(Y)+\ell_W\le2\mu+4\binom\mu2+2u\mu$.

Thus $\sigma_H(Y)+e(Y,W)\le2\mu(\mu+u)+w$. Outside $V(H)\cup W$ remain
only the vertices $z_T$ for $T\in\A$ and the cycles in $\C\setminus\A$.
Since $d(z_T,Y)\le|Y|=2\mu+u$, \eqref{eq:start-rem} gives
\[
\begin{aligned}
 2k(2\mu+u)\le\sigma_G(Y)
 &=\sigma_H(Y)+e(Y,W)+\sum_{T\in\A}d(z_T,Y)
        +\sum_{C\in\C\setminus\A}e(Y,C)\\
 &\le 2\mu(\mu+u)+w+(2\mu+u)a_0+\sum_{C\in\C\setminus\A}(4\mu+2u-\beta_C)\\
 &=(2\mu+u)b+u\mu+w-\sum_{C\in\C\setminus\A}\beta_C,
\end{aligned}
\]
where $b=\mu+2t-a_0$. For the original $\C,\M$, $\beta_T=1$ for $T\in\A$ and $m_1+a_0\le\mu$, so~\eqref{eq:orderbound} gives
\[
 (2\mu+u)\eta\le u\mu+w-\sum_{C\in\C\setminus\A}\beta_C
 \le u\mu+u+\mu-\eta .
\]
Since $\eta\ge1$, this gives $(1-u)\mu+1\le0$, contrary to $u\le1$.
\end{proof}

\section{Edges joining the paths to a cycle}\label{sec:cross}

Suppose that $R$ is independent and $c(G)<k$. For a family $\C$ of $t$ disjoint cycles
let $m$ be the maximum number of disjoint $S$-paths in $F=G-V(\C)$. Suppose that some $\C$ satisfies
\begin{equation}\label{eq:feasible}
 a_C\le4\quad(C\in\C),\qquad m\ge2(k-t)
\end{equation}
and we choose such a family $\C$ such that
\begin{enumerate}
\item\label{part:t} $t$ is maximum,
\item\label{part:length} subject to \partref{part:t}, $|V(\C)|$ is minimum, and
\item\label{part:paths} subject to \partref{part:t} and \partref{part:length},
$m+|V(\C)\cap R|$ is maximum.
\end{enumerate}
For a new family $\C'$ let $t'=|\C'|$, $F'=G-V(\C')$ and let $m'$ be the maximum
number of disjoint $S$-paths in $F'$. Once $\C'$ satisfies~\eqref{eq:feasible}, we use
\partref{part:length} only if $t'=t$ and \partref{part:paths} only if also $|V(\C')|=|V(\C)|$. Let $r=k-t$.
Fix a family $\M$ of $m$ disjoint $S$-paths in $F$ and form $J,M$ as in Section~\ref{sec:setup}.
\begin{lemma}\label{lem:short}
Let $C\in\C$ and $x\in S_F$. Every open arc of $C$ between two neighbours
of $x$ contains at most one vertex of $S$. If $a_C=4$, then $d(x,C)\le2$,
with equality only if the two neighbours of $x$ on $C$ lie in $S$ and
are opposite in the cyclic order of $S\cap V(C)$. If $a_C=3$, then $d(x,C)\le3$, with equality only if
$N_G(x)\cap V(C)=S\cap V(C)$.
\end{lemma}
\begin{proof}
Suppose that an open arc of $C$ between two neighbours of $x$ contains
at least two vertices of $S$. By Observation~\ref{obs:shorten}\partref{arc:free} the arc
contains an $S$-path, and the other arc with $x$ gives a shorter cycle
using at most $a_C-1$ vertices of $S$. Replacing $C$ by this cycle leaves
the new path and every path in $\M$ avoiding $x$. Thus $m'\ge m$ and $t'=t$,
contrary to \partref{part:length}. If $a_C=4$, the two open arcs of $C$ between any two neighbours
of $x$ each contain one vertex of $S$. Thus these neighbours lie in $S$ and
are opposite in $S\cap V(C)$. No three are pairwise opposite. For $a_C=3$
apply the remark after Observation~\ref{obs:shorten}.
\end{proof}

Suppose that we add a cycle in $F$ or replace $C\in\C$ by two disjoint cycles
in $G[V(C)\cup V(F)]$, each new cycle using at most four vertices of $S$.
Then $t'=t+1\le c(G)<k$. In total the new cycles meet at least $m-2r+3$ paths of $\M$. Otherwise $m'\ge m-(m-2r+2)=2(r-1)$, contrary to \partref{part:t} by~\eqref{eq:feasible}.
\begin{lemma}\label{lem:girth}
The multigraph $J$ is simple, $c(J)<r$, and each cycle of length at most
four in $J$ meets at least $m-2r+3$ edges of $M$.
\end{lemma}
\begin{proof}
By Lemma~\ref{lem:lift}, $r$ disjoint cycles in $J$ would give $r$ disjoint cycles
in $F$, contrary to $c(G)<t+r$. Each cycle $D$ of length at most four in $J$
gives a cycle in $F$ using at most four vertices of $S$. It meets at least
$m-2r+3$ paths of $\M$, so $D$ meets the corresponding edges of $M$ by
Lemma~\ref{lem:lift}. As $m-2r+3\ge3$, $J$ has no $2$-cycle.
\end{proof}

For $C\in\C$ let $B_C=\{v\in S_F:d(v,C)\ge3\}$. We claim that
$|B_C\setminus V(M)|\le1$. Suppose that distinct $x,y\in B_C$ lie outside
$V(M)$, and hence outside $V(\M)$. If $|C|\ge4$, Observation~\ref{obs:shorten}\partref{arc:short}
gives a shorter cycle in $G[V(C)\cup\{x\}]$ using at most $a_C$ vertices of $S$. Replacing $C$ by this cycle preserves $\M$ and $t$,
contrary to \partref{part:length}. Thus $C$ is a triangle and $x,y$ are
adjacent to every vertex of $C$. For $v\in S\cap V(C)$ replace $v$ on $C$
by $x$. Now $\M\cup\{yv\}$ gives $m'\ge m+1$, but $t$, $|V(\C)|$ and
$|V(\C)\cap R|$ are unchanged, contrary to \partref{part:paths}.
\begin{lemma}\label{lem:cross}
Let $C\in\C$, $A\subseteq S_F$ and $q=\nu(J[A])$. Let $I$ be the set
of isolated vertices of $J[A]$. Suppose that either $A=S_F$, or
$m\ge2r+2$, $q\ge2$ and $|I\cap B_C|<q$. Then
\begin{equation}\label{eq:cross}
 \tau_C(A)\ge0,\qquad \tau_C(A)\ge2\quad\text{if }a_C=2.
\end{equation}
\end{lemma}
\begin{proof}
If $A=S_F$, take $M_A=M$, $\mathcal Q=\M$ and $q=m$. Otherwise choose a maximum
matching $M_A$ of $J[A]$ covering as many vertices of $B_C$ as possible.
Here $M_A$ may depend on $C$, but $J,M$ are fixed. Let $\mathcal Q$ consist of
the $q$ disjoint $S$-paths corresponding to $M_A$ by Lemma~\ref{lem:lift}.
In both cases $q\ge2$. Let $U=A\setminus V(M_A)=A\setminus V(\mathcal Q)$.

Let $W$ consist of the vertices of two distinct paths in $\mathcal Q$, the vertices
of one path in $\mathcal Q$ together with a vertex of $U$, or two vertices of $U$. If $A=S_F$,
then $\mathcal Q=\M$ and $W$ meets at most $2\le m-2r+2$ paths of $\M$.
Otherwise each edge of $M_A$ meets at most two edges of $M$. By Lemma~\ref{lem:lift}
the corresponding path meets at most two paths of $\M$. Each vertex of $U$
lies on at most one path of $\M$. Thus $W$ meets at most $4,3,2$ paths of $\M$, respectively, and $m-2r+2\ge4$. In either case at least $2(r-1)$ paths of $\M$ avoid $W$.
Thus $G[V(C)\cup W]$ has no two disjoint cycles using at most four vertices
of $S$ each, as they could replace $C$ and increase $t$, contrary to \partref{part:t}.

We claim that $|U\cap B_C|<q$. For $A=S_F$ we proved above that
$|B_C\setminus V(M)|\le1<q$. Suppose that $A\subsetneq S_F$ and $|U\cap B_C|\ge q$.
Since $|I\cap B_C|<q$ and $q\ge2$, choose distinct $y,w\in U\cap B_C$ with
$y$ nonisolated in $J[A]$. Let $v$ be a neighbour of $y$ in $J[A]$.
As $M_A$ is maximum and misses $y$, some $vz\in M_A$ covers $v$. Then $z\in B_C$,
since otherwise replacing $vz$ by $vy$ covers one more vertex of $B_C$, contrary to the choice of $M_A$.

Now $y,z\in B_C$, so $a_C\le3$ by Lemma~\ref{lem:short}. They have a common
neighbour $a$ on $C$, since both are adjacent to all of $S\cap V(C)$ if $a_C=3$
and $d(y,C)+d(z,C)\ge6>|C|$ if $a_C=2$.
By Lemma~\ref{lem:lift}, $yvz$ in $J[A]$ gives a $(y,z)$-path $D$ in $F$.
If $yv,vz$ belong to the same star, $D$ omits $v$. In either case
$V(D)\cap S\subseteq\{y,v,z\}$, so $w\notin V(D)$. Close $D$ with $ya,za$.
Take two neighbours $b,c$ of $w$ on $C-a$. The $(b,c)$-subpath of $C-a$
and $wb,wc$ form a disjoint cycle. Each cycle uses at most four vertices of $S$.
As $yvz$ meets at most three edges of $M$, $D$ meets at most three paths of
$\M$ by Lemma~\ref{lem:lift}. At most one more path of $\M$ contains $w$. Thus the cycles meet at
most $4\le m-2r+2$ paths of $\M$, contrary to \partref{part:t}.

Let $g=2|A|-e(A,C)$. By~\eqref{eq:pairs},
$g=\sum_{P\in\mathcal Q}(4-h_C(P))+\sum_{z\in U}(2-d(z,C))$.
Since $\tau_C(A)=g+b_C+2-a_C$, it suffices to prove $g\ge2$ for $a_C=4$,
$g\ge1$ for $|C|=3$ and $g\ge0$ otherwise. For $a_C=2$ these bounds
give $\tau_C(A)=g+b_C\ge2$ whether $b_C=1$ or $2$.
\casehead{Case 1. $U\cap B_C=\varnothing$}
For any two distinct paths $P,Q\in\mathcal Q$ we claim that
\[
 h_C(P)+h_C(Q)\le
 \begin{cases}
  6 & \text{if }a_C=4,\\
  7 & \text{if }|C|=3,\\
  8 & \text{otherwise}.
 \end{cases}
\]
Suppose to the contrary that $P,Q$ violate this bound, with $h_C(P)\ge h_C(Q)$.

Let $a_C=4$. By Lemma~\ref{lem:short}, $h_C(P)=4$ and $h_C(Q)\ge3$.
Write $v_1,v_2,v_3,v_4$ for the vertices of $S$ in order on $C$. Each end
of $P$ is adjacent to an opposite pair $\{v_1,v_3\}$ or $\{v_2,v_4\}$.
Let $x,y$ be the ends of $Q$ with $x$ adjacent to $v_1,v_3$, say. Choose a
neighbour $z$ of $y$ on $C$. Each $(v_1,v_3)$-arc of $C$ has just one internal
vertex in $S$. Hence for some $i\in\{1,3\}$ there is a $(z,v_i)$-arc $L$ of $C$
with no internal vertex in $S$. Take $L$ trivial if $z=v_i$. Then $Q,L,yz,xv_i$
form a cycle with at most four vertices of $S$.

Since $|V(L)\cap S|\le2$, choose two successive vertices $a,b$ of $S$ along
$C-V(L)$. They belong to different opposite pairs. If both ends of $P$ are
adjacent to the same pair, close $P$ through the vertex of that pair in
$\{a,b\}$. Otherwise use the $(a,b)$-subpath of $C-V(L)$. This gives a disjoint
cycle with at most four vertices of $S$, contrary to \partref{part:t}.
\par Let $a_C\le3$. If $h_C(P)\ge7$, then $C$ is an alternating quadrilateral
by Lemma~\ref{lem:short}. By Observation~\ref{obs:arcs}, the ends of $P$ form
disjoint triangles with opposite edges of $C$, contrary to \partref{part:t}.
Thus $h_C(P)\le6$. As $h_C(P)\ge h_C(Q)$, we have $h_C(P)\ge5$ if $|C|\ge4$ and $h_C(P)\ge4$ if $|C|=3$.

The ends of $P$ have a common neighbour $v$ on $C$ with $|S\cap V(C-v)|\le2$.
For $|C|=3$ or $a_C=2$ this follows from $h_C(P)>|C|$. Otherwise $a_C=3$
and $h_C(P)\ge5$. By Lemma~\ref{lem:short}, one end of $P$ is adjacent to
all of $S\cap V(C)$. The other has at least two neighbours on $C$, at most
one in $R$ by the remark after Observation~\ref{obs:shorten}. Thus $v$ can be chosen in $S$.

Close $P$ through any such $v$. Two edges from $\ep Q$ to $C-v$ would
form a disjoint cycle with the subpaths of $Q$ and $C-v$ joining their
respective ends. Each subpath contains at most two vertices of $S$, and at most
one is trivial since $G$ is simple. Hence $e(\ep Q,C-v)\le1$. If $h_C(Q)\ge3$, both ends of $Q$ are adjacent
to $v$. Closing $Q$ through $v$ instead leaves $h_C(P)-2\ge2$ edges from
$\ep P$ to $C-v$, again giving two disjoint cycles. Thus $h_C(Q)\le2$.
A violation now requires $|C|=3$, $h_C(P)=6$ and $h_C(Q)=2$. Choose
$v\in V(C)$ with no neighbour in $\ep Q$. Both ends of $P$ are adjacent
to $v$, yet $e(\ep Q,C-v)=2$, a contradiction.
\par Summing over all pairs counts each $h_C(P)$ exactly $q-1$ times.
Hence $\sum_{P\in\mathcal Q}h_C(P)$ is at most $3q$ if $a_C=4$, $7q/2$ if
$|C|=3$ and $4q$ otherwise. Since $d(z,C)\le2$ for $z\in U$,
$g\ge4q-\sum_{P\in\mathcal Q}h_C(P)$. This gives $g\ge q\ge2$, $g\ge q/2\ge1$
and $g\ge0$, respectively.

\casehead{Case 2. $U\cap B_C\ne\varnothing$}
Take $z\in U$ maximizing $d(z,C)$. For every $P\in\mathcal Q$,
\begin{equation}\label{eq:away}
 h_C(P)\le3,\qquad h_C(P)\le2\quad\text{if }d(z,C)=4.
\end{equation}
Indeed, $a_C\le3$ by Lemma~\ref{lem:short}. If~\eqref{eq:away} fails, $h_C(P),d(z,C)\ge3$ and
one is at least four. The remark after Observation~\ref{obs:arcs} gives two disjoint cycles
in $G[V(C)\cup V(P)\cup\{z\}]$ using at most $a_C+1\le4$ vertices of $S$ each, contrary to \partref{part:t}.

If $d(z,C)=4$, then $C$ is an alternating quadrilateral. Any other
$w\in U\cap B_C$ would form disjoint triangles with $z$ and opposite edges
of $C$ by Observation~\ref{obs:arcs}, contrary to \partref{part:t}.
Thus $2-d(z,C)=-2$ is the only negative term in $g$, so~\eqref{eq:away} gives $g\ge2q-2\ge2$.
If $d(z,C)=3$, then $4-h_C(P)\ge1$ for every $P\in\mathcal Q$ and $2-d(w,C)=-1$
for $w\in U\cap B_C$. Thus $g\ge q-|U\cap B_C|\ge1$.
\end{proof}

\begin{corollary}\label{cor:one}
Under the assumptions of this section, if $f_k(G,S)\ge2k$, then $r=1$.
\end{corollary}
\begin{proof}
Suppose that $r\ge2$. By Lemmas~\ref{lem:lift} and~\ref{lem:girth}, $J$ is simple, $c(J)<r$
and each cycle of length at most four in $J$ meets at least $m-2r+3$ edges
of the maximum matching $M$, where $m\ge2r$. Let $A$ be given by
Lemma~\ref{lem:matching}. If $A\subsetneq S_F$, then $m\ge2r+2$ and $\nu(J[A])\ge2$.
Let $I$ be the set of isolated vertices of $J[A]$. Since $|B_C\setminus V(M)|\le1$, Lemma~\ref{lem:matching}\partref{part:proper} gives
$|I\cap B_C|\le |I\cap V(M)|+\min\{1,|I\setminus V(M)|\}<\nu(J[A])$ for each $C\in\C$.
Whether $A=S_F$ or $A\subsetneq S_F$, Lemma~\ref{lem:cross} gives $\tau_C(A)\ge0$ for every $C\in\C$. By~\eqref{eq:sum} and~\eqref{eq:star},
\[
 (2r-1)|A|+2r-|S_F\setminus A|\le\sigma_F(A)-|R_F|\le\sigma_J(A),
\]
contrary to~\eqref{eq:upper}. When $t=0$, the sum in~\eqref{eq:sum} is empty.
\end{proof}

\section{The remaining forest}\label{sec:proof}

\begin{theoremproof}{thm:main}
Suppose that $(G,S)$ is a counterexample to Proposition~\ref{prop:degree} minimizing
$|G|$ and then $e(G)$. Deleting an edge of $G[R]$ preserves $f_k(G,S)$, so $R$
is independent. If $x\in R$ has degree at most one, deleting $x$ reduces $|R|$
by one and increases the sum in $f_k(G,S)$ by at most one, contrary to the minimality of $|G|$.

Every edge $xy$ with $x\in R$ lies in a triangle. Otherwise $y\in S$ and $x,y$
have no common neighbour. Following~\cite{kkm18}, contract $xy$ to $v$ and
let $S'=(S\setminus\{y\})\cup\{v\}$. Then $d_{G/xy}(v)=d_G(x)+d_G(y)-2\ge d_G(y)$
and all other degrees are unchanged. Thus $|S'|=|S|$ and $f_k(G/xy,S')>f_k(G,S)$.
By minimality $G/xy$ has $k$ disjoint cycles. On a cycle containing $v$
replace the subpath $avb$ by $awb$ if $a,b$ have a common neighbour
$w\in\{x,y\}$ in $G$, and by $axyb$ otherwise, interchanging $a,b$ if
necessary. This gives $k$ disjoint cycles in $G$, a contradiction.

Attach $(2k-d_G(v))^+$ leaves to each $v\in S$ to form $H$. Then
$|S|\ge3k+1$, $d_H(v)\ge2k$ for $v\in S$ and $V(H)\setminus S$ is independent
of size $|S|-f_k(G,S)\le|S|-2k$. By Lemma~\ref{lem:start}, $H$ contains
$t_0$ disjoint cycles, each using at most three vertices of $S$, leaving
at least $2(k-t_0)$ disjoint $S$-paths. No new leaf lies on a cycle or
an $S$-path, so~\eqref{eq:feasible} holds in $G$. Choose $\C$ by
\partref{part:t}--\partref{part:paths} of Section~\ref{sec:cross}. By Corollary~\ref{cor:one},
$t=k-1$ and $m\ge2$. As $c(G)<k$, $F$ is a forest and $G[V(F)\cup V(C)]$
has no two disjoint cycles for any $C\in\C$.

Let $s=|S_F|$, $e_S=e(F[S_F])$ and $\ell=p(F)$. Since $m\ge2$, $s\ge4$.
Let $j$ count the components of $F$ meeting $S_F$. For $C\in\C$ let $\tau_C=\tau_C(S_F)$
and $e_C=e(S_F,C)$. Since $F[S_F]$ has at least $j$ components,
$e_S\le s-j$. Applying Lemma~\ref{lem:cross} and~\eqref{eq:tree} with $A=S_F$ gives
\begin{equation}\label{eq:forestsum}
 2\le 2+\sum_{C\in\C}\tau_C\le e_S-\ell\le s-j-\ell .
\end{equation}
Hence $\tau_C\le e_S-\ell-2$ for every $C\in\C$. Since $\ell\ge j$ and $\beta_C\le2$,
\begin{equation}\label{eq:forestbound}
 e_C=2s-\beta_C-\tau_C\ge2s-\beta_C-e_S+\ell+2
 \ge s+j+\ell+2-\beta_C\ge s+2j .
\end{equation}
\begin{claim}\label{cl:forestredge}
If some edge of $F$ has an end in $R_F$, then $a_C=2$ for some $C\in\C$.
\end{claim}
\begin{proof}
Suppose that $F$ has such an edge but $a_C\ge3$ for all $C\in\C$.
If $\M$ contains a two-edge path, choose an edge $uv$ of this path with
$u\in R_F$. Otherwise choose any edge $uv$ of $F$ with $u\in R_F$.
In either case $uv$ meets at most one path of $\M$. The edge $uv$ lies
in a triangle $uvq$. Since $F$ is a forest, $q$ lies on some $C\in\C$.

Replace $C$ by $uvq$. Two successive vertices of $S$ on $C-q$ bound
an $S$-path, so $m'\ge m-1+1=m$. Thus~\eqref{eq:feasible} holds with $t'=t$.
By \partref{part:length}, $|C|=3$, so $V(C)\subseteq S$. Now $|V(\C')|=|V(\C)|$
but $|V(\C')\cap R|=|V(\C)\cap R|+1$, contrary to \partref{part:paths}.
\end{proof}
In both cases below we shall replace a cycle $C\in\C$ when $V(G)=S$ and
$m=2$. Suppose that the new cycle has length $|C|$, avoids all other cycles
of $\C$ and leaves two disjoint edges in $F'$. Then $|C|\le4$ and
$m'\ge2=2(k-t')$, so $\C'$ satisfies~\eqref{eq:feasible}. Since $t'=t$ and
$|V(\C')|=|V(\C)|$, $\C'$ satisfies \partref{part:t} and \partref{part:length}.
As $R=\varnothing$, \partref{part:paths} for $\C$ gives $m'\le m=2$. Thus
$m'=2$ and $\C'$ also satisfies \partref{part:paths}. Also $F'$ is a forest since $t'=k-1$ and $c(G)<k$.
\casehead{Case 1. $s=4$}
By~\eqref{eq:forestsum}, $\ell=j=1$, $e_S=3$ and $\tau_C=0$ for all $C$.
Thus $a_C\ge3$ by Lemma~\ref{lem:cross}. Since $F$ is connected,
Claim~\ref{cl:forestredge} gives $V(F)=S_F$. The tree $F$ has order four
and two disjoint edges, so $F$ is a path and $m=2$.

Suppose that $b_C\ge1$ for some $C$. Then $e_C=8-\beta_C\ge8$ if $a_C=3$
and $e_C\ge7$ if $a_C=4$. Since $e_C>6=\max\{3j,2j+4\}=s+j+1$,
only \partref{part:centre} of Lemma~\ref{lem:tree} can hold for $T=F$, $Y=S_F$.
Thus $e_C\le4+d(p,C)$ for some $p\in V(F)$, as $F-p$ has at most two components. Yet $d(p,C)\le3$ if $a_C=3$ and
$d(p,C)\le2$ if $a_C=4$ by Lemma~\ref{lem:short}, a contradiction.

Hence $V(G)=S$. For $C\in\C$ let $D$ consist of $F$, $C$ and the
$e_C=8-\beta_C=10-|C|$ edges between them. Then $c(D)=1$. A shorter cycle
in $D$ leaving two disjoint edges could replace $C$ with $t'=t$, $m'\ge2$,
contrary to \partref{part:length}. If $|C|=4$, Lemma~\ref{lem:short} excludes consecutive neighbours
on $C$ for any vertex of $F$. Thus $d(x,C)\le2$ for each end $x$ of $F$ by Lemma~\ref{lem:p4}.

Fix $C\in\C$ and label $F=v_1v_2v_3v_4$ as in Lemma~\ref{lem:p4}. Let $x=v_1$.
By Lemma~\ref{lem:p4}, some neighbour $z$ of $v_2$ on $C$ can be replaced by $x$
to give a cycle of length $|C|$. Since $v_2z,v_3v_4\in E(F')$, the new family
$\C'$ satisfies \partref{part:t}--\partref{part:paths} by the preceding argument.
Since $V(F')=\{z,v_2,v_3,v_4\}$, applying~\eqref{eq:forestsum} to $\C'$ gives
$2\le2+\sum_{D\in\C'}\tau_D(V(F'))\le e(F')-p(F')=4-2p(F')\le2$.
Equality in~\eqref{eq:tree} for $\C'$ with $A=V(F')$ gives $d_G(x)\ge2k$ since $x\in S\setminus A$.
Yet in the original family $x$ has one neighbour in $F$ and at most two on each $C\in\C$,
so $d_G(x)\le1+2t=2k-1$, a contradiction.
\casehead{Case 2. $s\ge5$}
By~\eqref{eq:forestsum}, $s>j$, so~\eqref{eq:forestbound} gives $e_C\ge s+2j>\max\{3j,2j+4\}$.
Apply Lemma~\ref{lem:tree} with $T=F$, $Y=S_F$ to each $C\in\C$.
If \partref{part:universal} holds for some $C$, then $e_C\ge s+2j>s+j$ forces $e_C=s+j+1$
and $S_F\subseteq N_G(q)$ for some $q\in V(C)$. Thus $j=1$ and $e_C=s+2$. Equality in~\eqref{eq:forestbound}
gives $\beta_C=2$ and $e_S=s-1$. Hence $C$ is a quadrilateral in $G[S]$
and $F[S_F]$ is connected. Any two-edge $S$-path in $F$ would form a
cycle with the path in $F[S_F]$ joining its ends. Thus each $P\in\M$ is
an edge. For $uv\in\M$ replace $C$ by $uvq$ and $uv$ by an edge of $C-q$.
Then $t'=t$ and $m'\ge m$, contrary to \partref{part:length}.

Hence by Lemma~\ref{lem:tree}\partref{part:centre}, for each $C\in\C$ some $p_C\in V(F)$ satisfies
\begin{equation}\label{eq:p}
 e(S_F\cap V(B),C)\le2\qquad\text{for each component $B$ of $F-p_C$.}
\end{equation}
If $p_C\in R_F$, the $s-e_S$ components of $F[S_F]$ lie in at most $s-e_S$
components of $F-p_C$. By~\eqref{eq:p}, $e_C\le2(s-e_S)$, so $\tau_C\ge2e_S-2>e_S-\ell-2$,
contrary to~\eqref{eq:forestsum}. Thus $p_C\in S_F$.

For $p=p_C$ let $A_p=S_F\setminus\{p\}$ and $z_p=\max\{1,e(F[A_p])\}$.
At most $s-1-e(F[A_p])$ components of $F-p$ meet $A_p$, since each
contains a component of the forest $F[A_p]$. Also, some path of $\M$ avoids
$p$ and joins two vertices of $A_p$, so at most $s-2$ components meet $A_p$.
Thus~\eqref{eq:p} gives $e(A_p,C)\le2(s-1-z_p)$ and hence
\begin{equation}\label{eq:large}
 \tau_C(A_p)\ge2z_p-\beta_C,\qquad
 \tau_C=\tau_C(A_p)+2-d(p,C)\ge2z_p-2 .
\end{equation}
Here $d(p,C)+\beta_C\le4$ by Lemma~\ref{lem:short} for $a_C\ge3$,
and by $d(p,C)\le |C|$ for $a_C=2$.

We claim that all $p_C$ coincide. For $k=2$ this follows from $t=1$.
Suppose that $p_C\ne p_D$. Then $d_{F[S_F]}(p_C)+d_{F[S_F]}(p_D)\le e_S+1$
since only $p_Cp_D$ can be counted twice. As $z_p\ge e_S-d_{F[S_F]}(p)$,
$z_{p_C}+z_{p_D}\ge e_S-1$. By~\eqref{eq:forestsum} and~\eqref{eq:large},
\[
 e_S-\ell-2\ge\tau_C+\tau_D\ge2(e_S-1)-4,\qquad \ell+2\le e_S\le4-\ell.
\]
Thus $\ell=1$, $e_S=3$ and all $\tau_C=0$. As $e(F)\ge s-1>e_S$, an edge
of $F$ meets $R_F$. By Claim~\ref{cl:forestredge} and Lemma~\ref{lem:cross}, some $\tau_C\ge2$, a contradiction.

For the common vertex $p$, sum the first bound in~\eqref{eq:large} over $\C$ and use~\eqref{eq:tree}
with $A=A_p$, $X=\{p\}$. Since $\beta_C\le2$ and $e_S-d_F(p)\le e_S-d_{F[S_F]}(p)\le z_p$,
\begin{equation}\label{eq:last}
 t(2z_p-2)\le\sum_{C\in\C}\tau_C(A_p)
 \le e_S-\ell-d_F(p)\le z_p-\ell\le z_p-1 .
\end{equation}
Since $(2t-1)(z_p-1)\le0$ and $t,z_p\ge1$, we have $z_p=1$ and equality
in~\eqref{eq:last}. Thus $\ell=e_S-d_F(p)=1$. Each $\tau_C(A_p)\ge2-\beta_C\ge0$,
so their sum is zero only if $\tau_C(A_p)=0$ and $\beta_C=2$ for every
$C\in\C$. Hence each $C$ is a quadrilateral in $G[S]$, and equality
in~\eqref{eq:tree} gives $d_G(v)\ge2k$ for all $v\in V(\C)\subseteq S\setminus A_p$.

By Claim~\ref{cl:forestredge}, no edge of the tree $F$ meets $R_F$, so $V(G)=S$.
Since $e_S-d_F(p)=1$, precisely one edge $xy$ of $F$ avoids $p$. A matching
uses at most one edge at $p$, so $2\le m=\nu(F)\le2$.
Each of the $s-3\ge2$ vertices of $F$ outside $\{p,x,y\}$ is a leaf
adjacent to $p$. Choose two such leaves $u,u'$.
For $C\in\C$, $\tau_C(A_p)=0$ gives $e(A_p,C)=2(s-2)$. By~\eqref{eq:p}
each of the $s-2$ components of $F-p$ sends two edges to $C$.
Thus the two neighbours of $u$ on $C$ are opposite by Lemma~\ref{lem:short}.

Fix $C=abcd\in\C$ with $a,c$ the neighbours of $u$ on $C$.
Replace $abcd$ by $aucd$ (Figure~\ref{fig:leaf}). The disjoint edges $xy,pu'$ remain
in $F'$, so $\C'$ satisfies \partref{part:t}--\partref{part:paths} by the same argument as in the case $s=4$.
Each $D\in\C'$ is a quadrilateral in $G[S]$. Since $b\in S\cap V(F')$,
Lemma~\ref{lem:short} applied to $\C'$ gives $d(b,D)\le2$ for each $D\in\C'$.
Now $F'-b=F-u$ is a tree since $u$ is a leaf of $F$. Two neighbours of $b$
in $F-u$ would form a cycle in $F'$ with $b$ and the path joining them in $F-u$.
Hence $d_G(b)\le2t+1=2k-1$, contrary to $d_G(b)\ge2k$ from equality
in~\eqref{eq:tree} for $\C$. This proves Proposition~\ref{prop:degree} and hence Theorem~\ref{thm:main}.
\end{theoremproof}

\begin{figure}[htbp]\centering\small
\begin{tikzpicture}[x=.96cm,y=.89cm,n/.style={circle,fill,inner sep=1.65pt}]
\draw[thin,gray] (0,1)--(1.45,0)--(0,-1) (2.7,0)--(2.7,-1) (2.7,0)--(3.65,.8);
\draw[very thick] (-1,0)--(0,1)--(.49,0)--(0,-1)--cycle;
\draw[thick,dashed] (1.45,0)--(2.7,0) (3.65,.8)--(4.72,.8);
\node[n,label=left:$d$] at (-1,0) {};
\node[n,label=above:$a$] at (0,1) {};
\node[n,label=below:$c$] at (0,-1) {};
\node[n,label=left:$b$] at (.49,0) {};
\node[n,label=below:$u$] at (1.45,0) {};
\node[n,label=above:$p$] at (2.7,0) {};
\node[n,label=below:$u'$] at (2.7,-1) {};
\node[n,label=above:$x$] at (3.65,.8) {};
\node[n,label=above:$y$] at (4.72,.8) {};
\draw[->] (5.18,0)--(6.28,0);
\begin{scope}[xshift=8.1cm]
\draw[thin,gray] (0,1)--(.49,0)--(0,-1) (1.45,0)--(2.7,0)--(3.65,.8);
\draw[very thick] (-1,0)--(0,1)--(1.45,0)--(0,-1)--cycle;
\draw[thick,dashed] (2.7,0)--(2.7,-1) (3.65,.8)--(4.72,.8);
\node[n,label=left:$d$] at (-1,0) {};
\node[n,label=above:$a$] at (0,1) {};
\node[n,label=below:$c$] at (0,-1) {};
\node[n,label=left:$b$] at (.49,0) {};
\node[n,label=below:$u$] at (1.45,0) {};
\node[n,label=above:$p$] at (2.7,0) {};
\node[n,label=below:$u'$] at (2.7,-1) {};
\node[n,label=above:$x$] at (3.65,.8) {};
\node[n,label=above:$y$] at (4.72,.8) {};
\end{scope}
\end{tikzpicture}
\caption{Replacing $abcd$ by $aucd$ leaves the disjoint edges $xy,pu'$ in $F'$. Here $px\in E(F)$.}
\label{fig:leaf}
\end{figure}
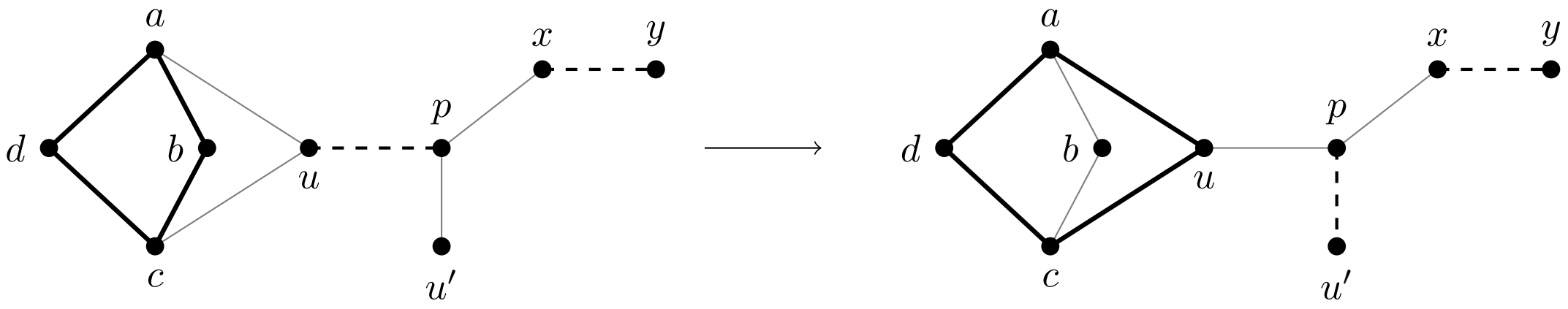

\par
\smallskip
\noindent\textbf{Declaration on the use of generative AI.}
We used ChatGPT to develop and revise the proofs, text and figures.

\end{document}